\documentclass[11pt]{amsart}
\usepackage{amsmath,amssymb,amsthm}
\usepackage[margin=1.1in]{geometry}
\usepackage{enumitem}
\usepackage{array}
\usepackage{longtable}
\usepackage{xcolor}
\usepackage[colorlinks=true,linkcolor=blue!50!black,citecolor=blue!50!black,urlcolor=blue!50!black]{hyperref}

\newtheorem{theorem}{Theorem}[section]
\newtheorem{lemma}[theorem]{Lemma}
\newtheorem{proposition}[theorem]{Proposition}
\newtheorem{corollary}[theorem]{Corollary}
\theoremstyle{remark}
\newtheorem{remark}[theorem]{Remark}
\newtheorem{example}[theorem]{Example}
\theoremstyle{definition}
\newtheorem{defn}[theorem]{Definition}
\theoremstyle{plain}
\newtheorem{introthm}{Theorem}

\newcommand{\kb}{\overline{k}}

\newcommand{\fp}{\mathfrak{p}}
\newcommand{\fm}{\mathfrak{m}}
\newcommand{\fa}{\mathfrak{a}}

\newcommand{\id}{\mathrm{id}}

\newcommand{\field}[1]{\mathbb{#1}}
\newcommand{\N}{\field{N}}

\DeclareMathOperator{\Ann}{Ann}
\DeclareMathOperator{\Supp}{Supp}

\title[The Ohm--Rush content function IV]{The Ohm--Rush content function IV:\\ Geometry, fibers, and transitivity}
\author{Neil Epstein}
\address{Department of Mathematical Sciences \\ George Mason University \\ Fairfax, VA  22030\\
USA}
\email{nepstei2@gmu.edu}
\date{December 23, 2026}

\begin{document}

\begin{abstract}
An algebra $S$ over a ring $R$ is Ohm--Rush if each $f\in S$ has a smallest
ideal $c(f)$ of $R$ with $f\in c(f)S$, and a content algebra if, in addition,
it is faithfully flat and satisfies the Dedekind--Mertens formula. We show that
a faithfully flat Ohm--Rush algebra is content exactly when its fibers over the
points of every blowup of $\operatorname{Spec}R$ are integral. Consequently,
being content is a local property, and content algebras are transitive. Over
any ring, faithfully flat weak content algebras are semicontent, but
semicontent algebras need not be content, even over a one-dimensional
Noetherian local domain. We show that $R\otimes_AB$ is content over every
$A$-algebra $R$ exactly when $B$ is faithfully flat and Mittag-Leffler over $A$
with geometrically integral fibers, and that adjoining two variables already
detects this, while one variable does not. The proof relies on Picavet's
characterization of flat Mittag-Leffler modules as those that
stay Ohm--Rush after every base change. We also construct excellent regular
algebras, in
characteristic $0$ and $p$, that are polynomial rings locally on the base but
are not Mittag-Leffler. These results answer questions from earlier papers in
this series.
\end{abstract}

\subjclass[2020]{Primary 13B02; Secondary 13A15, 13A18, 13B22, 13B25, 13C11, 13F40}

\keywords{content algebra, Ohm--Rush algebra, Dedekind--Mertens lemma,
semicontent algebra, weak content algebra, Mittag-Leffler module, blowup,
geometrically integral fibers}

\maketitle

\section{Introduction}\label{sec:intro}

For polynomials over a ring $R$, the content $c(f)$ is the ideal generated by
the coefficients of $f$, and the Dedekind--Mertens lemma from the 1890s
\cite{Ded-DM,Mer-DM} gives $c(f)^nc(g)=c(f)^{n-1}c(fg)$ for some $n$ depending
on $f$ and $g$ (see also \cite{HeiHu-content}). Ohm and Rush \cite{OhmRu-content} abstracted this. An
$R$-algebra $S$ is \emph{Ohm--Rush} if every $f\in S$ has a smallest ideal
$c(f)$ of $R$ with $f\in c(f)S$, and a \emph{content algebra} if, in addition,
it is faithfully flat and the Dedekind--Mertens formula holds for all
$f,g\in S$. Rush \cite{Ru-content} introduced \emph{weak content} algebras, in
which $\sqrt{c(fg)}=\sqrt{c(f)c(g)}$, and showed that a faithfully flat
Ohm--Rush algebra is weak content exactly when prime ideals extend to prime
ideals. Part~I of this series \cite{nmeSh-OR} introduced \emph{semicontent}
algebras: faithfully flat Ohm--Rush algebras in which $c(fg)=c(g)$ whenever
$c(f)=R$, and likewise after any localization of $R$. Every content algebra is
semicontent, and every semicontent algebra is weak content
\cite[Prop.~2.4]{nmeSh-OR2}. Parts~I, II and~III
\cite{nmeSh-OR,nmeSh-OR2,nmeSh-OR3} left several questions open:
whether the hierarchy collapses \cite[Question~5.1]{nmeSh-OR}, whether content
algebras are transitive \cite[Question~5.2]{nmeSh-OR}, whether being content is
a local property \cite[after Prop.~3.3]{nmeSh-OR2}, and which field extensions
$L/K$ make $L[x_1,\dots,x_n]$ a content algebra over $K[x_1,\dots,x_m]$
\cite[\S4]{nmeSh-OR2}. This paper answers all of them.
\enlargethispage{2pt}

The methods of Ohm and Rush \cite{OhmRu-content,Ru-content} and of Parts~I--III were
ideal-theoretic; geometry entered only through the topology of
$\operatorname{Spec}R$, as in \cite[Prop.~1.1(iii)]{Ru-content}. Geometric
methods entered first through the Ohm--Rush property itself. For a flat Ohm--Rush module $M$, the pure locus of
an element $x\in M$ is the open set $\operatorname{Spec}R\setminus V(c(x))$,
and openness of such loci gives local-to-global criteria for the Ohm--Rush
property and for intersection flatness
\cite[Lemma~3.6.4, Thm.~3.7.1, Prop.~3.7.2]{DET-MLiflat}. For the Frobenius,
these properties are tied to the singularities of the ring: for a regular local
ring, Frobenius intersection flatness amounts to purity of the relative
Frobenius of the completion map, Tate algebras are Frobenius intersection flat,
and the $F$-pure locus is open in new cases
\cite[Thm.~3.1.3, Cor.~5.5.3, Thm.~4.1.10]{DEST1}. This paper brings geometric
methods to content, semicontent and weak content. Rush's criterion already says
that weak content means integral fibers over the points of
$\operatorname{Spec}R$. Theorem~A below says that content means integral fibers
over the points of every blowup, and Theorem~C says that stable content means
geometrically integral fibers together with the Mittag-Leffler property. The
two kinds of geometry meet: the blowup of $\operatorname{Spec}R$ along $c(f)$
is an isomorphism over the pure locus of $f$, where semicontent gives
$c(fg)=c(g)$, and content asks that this identity extend across the
exceptional divisor (Remark~\ref{rem:pure}). These descriptions answer the
questions above, which had resisted ideal-theoretic
methods.

\begin{introthm}[Theorem~\ref{thm:fiber}, Proposition~\ref{prop:lg}, Corollary~\ref{cor:trans}]
Let $R\to S$ be faithfully flat and Ohm--Rush, over any ring $R$. The following
are equivalent:
\begin{enumerate}[label=\textup{(\arabic*)}]
  \item $S$ is a content $R$-algebra.
  \item $c(f)c(g)$ is integral over $c(fg)$ for all $f,g\in S$.
  \item $S\otimes_R\kappa(x)$ is a domain for every point $x$ of every blowup of
  $\operatorname{Spec}R$ along a finitely generated ideal.
\end{enumerate}
It follows from \textup{(2)} that being content is a local property, and that
content algebras are transitive.
\end{introthm}

Rush's criterion is condition (3) for the points of $\operatorname{Spec}R$
itself. So weak content and content differ only at blowup points, and there
the residue field must grow (Corollary~\ref{cor:grow}). Over a Pr\"ufer domain,
nonzero finitely generated ideals are invertible, so these blowups change
nothing, and Theorem~A recovers Rush's observation that flat weak content
algebras over a Pr\"ufer domain are content \cite[\S1]{Ru-content}; flat
implies faithfully flat here \cite[Thm.~3.2]{Ru-content}. When $R$ is a domain,
(2) says that $v(c(fg))=v(c(f))+v(c(g))$ for every valuation $v$ that is
nonnegative on $R$, a form of Gauss's lemma. Part~II showed that the
semicontent, weak content and Gaussian properties are local
\cite[Props.~3.1--3.3]{nmeSh-OR2}, but for content algebras it could treat only
semilocal bases \cite[Prop.~3.4]{nmeSh-OR2}: the exponent in the
Dedekind--Mertens formula may vary from one maximal ideal to another.
Condition~(2) involves no exponent, and integral closure commutes with
localization \cite[Prop.~1.1.4]{HuSw-book}, so being content is local over any
base. Proposition~\ref{prop:lg} gives a direct proof. Transitivity answers
\cite[Question~5.2]{nmeSh-OR}.

\begin{introthm}[Theorem~\ref{thm:ws}, Corollary~\ref{cor:primary}, Examples~\ref{ex:onedim} and~\ref{ex:Ln}]
Over any ring, every faithfully flat weak content algebra is semicontent, and
in it primary ideals extend to primary ideals. Semicontent algebras need not be
content, even over a one-dimensional Noetherian local domain in any
characteristic, or over a polynomial ring over a field.
\end{introthm}

So content $\Rightarrow$ semicontent $\Leftrightarrow$ weak content, and the
implication is strict. This settles \cite[Question~5.1]{nmeSh-OR} and the
questions in the abstract of \cite{nmeSh-OR2}, and removes the Noetherian
hypothesis from part of \cite[Thm.~6]{nme-McCoy}. Rush listed the extension of
primary ideals among the additional properties of content algebras
\cite[\S1]{Ru-content}; it already holds for weak content.

\begin{introthm}[Corollary~\ref{cor:C}, Theorem~\ref{thm:twovar}, Example~\ref{ex:onevar}]
For a ring map $A\to B$, the following are equivalent:
\begin{enumerate}[label=\textup{(\arabic*)}]
  \item $R\to R\otimes_AB$ is content for every $A$-algebra $R$.
  \item $A[x,y]\to B[x,y]$ is content.
  \item $A\to B$ is faithfully flat and Mittag-Leffler, and every fiber
  $B\otimes_A\kappa(\fp)$ is geometrically integral over $\kappa(\fp)$.
\end{enumerate}
One variable does not suffice, even when $A=\mathbb{Z}_{(p)}$ and $B$ is an
excellent regular Noetherian UFD.
\end{introthm}

Part~II obtained partial results on field extensions, for $K$ algebraically
closed in $L$, for $L/K$ primary, and for $L/K$ purely transcendental
\cite[\S4]{nmeSh-OR2}. By Theorem~C, $K[x_1,\dots,x_m]\to L[x_1,\dots,x_n]$ is
content for all $m\leq n$ exactly when $L/K$ is regular; over a field $K$,
condition (3) says that $B\otimes_K\overline{K}$ is a domain
(Theorem~\ref{thm:main}). Weak content, McCoy, power-content and pseudo-content
have stable versions of the same kind (Propositions~\ref{prop:stable}
and~\ref{prop:stablepseudo}, Remark~\ref{rem:mccoy}). The Mittag-Leffler
condition enters through Picavet's theorem \cite[Prop.~6]{Pic-contenu}: a flat
module is Mittag-Leffler exactly when it stays Ohm--Rush after every base
change. Picavet, contacted decades later, could no longer vouch for some steps
of his proof. Consequently, Datta, Epstein and Tucker proved the statement only
over Noetherian local rings, leaving the general case open
\cite[Remark~4.3.17]{DET-MLiflat}. Proposition~\ref{prop:picavet} clarifies
Picavet's proof over any ring, and shows that base changes to $A\ltimes A^n$
suffice for $n\in\N$. By Proposition~\ref{prop:ORtwo}, so does the single base
change to $A[x,y]$.

\begin{introthm}[Examples~\ref{ex:twist} and~\ref{ex:twistp}]
Let $A$ be either $\mathbb{Z}$ or $k[s]$, where
$k=\mathbb{F}_p(u_1,u_2,\dots)$ for a prime $p$. There is an excellent regular
UFD $B$, faithfully flat over $A$, such that $B\otimes_AA_\fp$ is a polynomial
ring over $A_\fp$ for every prime $\fp$ of $A$ and $B$ is Gaussian over $A$, but
$B$ is not Mittag-Leffler over $A$, and $A[t]\to B[t]$ is not Ohm--Rush.
\end{introthm}

The ring $B$ is even a directed union of polynomial rings $A[z]$ in one
variable (see after Example~\ref{ex:twist}), so it is algebraically flat in the
sense of Picavet \cite{Pic-aflat}. Eakin and Silver's ring
$\mathbb{Z}[x/p : p\text{ prime}]$ \cite{EakSi-almost}
is also a polynomial ring after localizing at each prime, but it is neither
Noetherian nor Ohm--Rush over $\mathbb{Z}$ \cite[Example~3.8]{nmeSh-OR3}. Part~III
showed that for Noetherian algebras over a one-dimensional base, the Ohm--Rush
property can be checked locally \cite[Thms.~3.4 and~3.6]{nmeSh-OR3}. By
Theorem~D, the Mittag-Leffler property cannot be checked locally even over
$\mathbb{Z}$, and the Ohm--Rush property cannot be checked locally over the
two-dimensional regular ring $\mathbb{Z}[t]$, although every prime of
$\mathbb{Z}[t]$ extends to a prime of $B[t]$. So the Mittag-Leffler hypothesis
in Theorem~C is global. What the local conditions miss is exactly openness of
pure loci (Corollary~\ref{cor:openpure}). In characteristic $p$, the infinite $p$-degree of $k$
is essential: over a field of finite $p$-degree, no ring built this way is
Nagata (Remark~\ref{rem:finitepdeg}).

Section~\ref{sec:pointwise} also introduces \emph{pseudo-content} algebras, in
which primary ideals extend to primary ideals, and shows that weak content is
power-content plus pseudo-content (Proposition~\ref{prop:wcpp}). For a
Noetherian ring $R$ of prime characteristic, $F_*R$ is pseudo-content exactly
when it is Ohm--Rush (Proposition~\ref{prop:frob}), as it is for F-finite regular rings
and excellent regular local rings \cite{KaLyZh-discrat,DEST1}; but it is
obviously never weak content over a Noetherian ring of positive dimension.
More generally, if $R\to S$ is b-nil formally smooth in the sense of Datta and
Olander \cite{DaOl-bnil}, then the relative Frobenius
$F_*R\otimes_RS\to S$ makes $S$ a pseudo-content algebra over
$F_*R\otimes_RS$ (see after Proposition~\ref{prop:frob}). Along the way we show that a Noetherian ring whose Frobenius is Ohm--Rush is a
regular ring times finitely many Artinian local rings
(Proposition~\ref{prop:noethFOR}). For Noetherian rings, this reduces the
problem raised in \cite[Rem.~8]{nme-regbracket}, of characterizing the rings
whose Frobenius is Ohm--Rush, to Artinian local rings. Without the Noetherian
hypothesis, $F_*R$ can be Ohm--Rush without being pseudo-content
(Example~\ref{ex:prodFOR}).

Section~\ref{sec:defs} fixes definitions and proves
Proposition~\ref{prop:picavet}, putting to rest the doubts about Picavet's
proof.
Sections~\ref{sec:pointwise} and~\ref{sec:fiber} prove Theorems~B and~A, and Section~\ref{sec:examples}
gives the examples for Theorem~B. Section~\ref{sec:gi} treats base change,
including Theorem~D, and Section~\ref{sec:poly} treats polynomial extensions.
Appendix~\ref{sec:status} collects the answers to questions from earlier
papers and summarizes the results in tables.

\subsection*{Use of AI}
This project has been an experiment to see whether writing a paper with strong AI collaboration is possible and/or a good idea.  I think the verdict is `yes, if done with care.' I started by asking Claude Opus 5.5 the questions raised in \cite{nmeSh-OR} about reversibility of a hierarchy of conditions defined by the Ohm--Rush content function.  I gave up on these questions about six years ago, so it seemed a good place to `kick the tires' on AI research.  After its stunningly quick success in answering these questions, I decided to write a paper with it where we answer all the other related questions, both those that have come up in subsequent papers and those that came up in the process of this investigation. 
In this way, much of the mathematics in this paper was
developed in conversation with Claude Opus 5.5 and 5.6. I posed
the questions, conjectures and definitions that drive the paper. These include
pseudo-content (Definition~\ref{def:pseudo}), the stability conditions
($\alpha$)--($\gamma$) of Section~\ref{sec:gi}, condition~(2) of
Theorem~\ref{thm:fiber}, and the questions answered by
Theorems~\ref{thm:ws} and~\ref{thm:twovar} and Examples~\ref{ex:twist}, \ref{ex:twistp} and~\ref{ex:onevar}.  Claude supplied most statements and proofs in their final
form and constructed Examples~\ref{ex:onedim}, \ref{ex:Ln}, \ref{ex:twist},
\ref{ex:twistp} and~\ref{ex:onevar}. It also proposed some results spontaneously,
notably Theorem~\ref{thm:dm} and Proposition~\ref{prop:gausstwo}. I
contributed the proof of Proposition~\ref{prop:sharp}, the extension of
Example~\ref{ex:onedim} to every characteristic, and the structure of the
proof of Theorem~\ref{thm:twovar}. I also saw that Picavet's
Proposition~6 \cite{Pic-contenu} applies, and I made all decisions about scope
and organization, reorganizing multiple times. Claude drafted most of the prose, which I revised, going line by line on printouts. A session with Microsoft Copilot, which draws on both Anthropic and OpenAI models, reviewed drafts, and a separate Claude session formalized results in Lean. Their suggested corrections and improvements, for example to Propositions~\ref{prop:frob} and~\ref{prop:conv} respectively, were adopted after checking. I have checked all
proofs and citations, take full responsibility for the paper's content, and am happy with the result.

\section{Definitions and background}\label{sec:defs}

This section fixes conventions and recalls the hierarchy of conditions studied
in the paper. It then records two tools used throughout. For a nonzero free
algebra, the content of an element is the ideal generated by its coordinates,
so the algebra stays faithfully flat and Ohm--Rush after any base change
(Lemma~\ref{lem:coords} and Corollary~\ref{cor:ff}). For a flat module, being
Mittag-Leffler is the same as staying Ohm--Rush after every base change
(Proposition~\ref{prop:picavet}); the proof clarifies Picavet's.

\subsection*{Conventions and the hierarchy}

All rings are commutative with $1$, and a domain has $0\neq 1$.
For an $R$-module $M$ and $x\in M$, the \emph{content} of $x$ is the ideal
\[
  c(x)=\bigcap\{\,I\subseteq R \text{ an ideal} \;:\; x\in IM\,\}.
\]
$M$ is \emph{Ohm--Rush} if $x\in c(x)M$ for every $x\in M$. Following
\cite{OhmRu-content} and \cite{nmeSh-OR}, an $R$-algebra $S$ is a \emph{content algebra} if:
\begin{enumerate}[label=(\roman*)]
  \item $S$ is faithfully flat over $R$;
  \item $S$ is Ohm--Rush as an $R$-module;
  \item \textup{(}Dedekind--Mertens\textup{)} for all $f,g\in S$ there is an
  integer $n\geq 1$ with
  \[
    c(f)^{n}\,c(g)=c(f)^{n-1}\,c(fg),
  \]
  where $c(f)^0=R$.
\end{enumerate}
Ohm and Rush \cite[\S6]{OhmRu-content} state faithful flatness as the pair of
conditions $c(rf)=r\,c(f)$ for all $r\in R$ and $f\in S$, and $c(S)=R$, where
$c(S)$ is the ideal generated by all contents; so does Nasehpour
\cite{Nas-zdcontent,Nas-ABconj}. For an Ohm--Rush algebra the pair is
equivalent to faithful flatness \cite[Cor.~1.6]{OhmRu-content} (see also
\cite[Prop.~2.3(2)]{nmeSh-OR2}). For a free nonzero algebra both formulations hold
(Corollary~\ref{cor:ff}).

Recall \cite[Def.~2.2]{nmeSh-OR2} that $R\to S$ is \emph{weak content} if it is
Ohm--Rush and $\sqrt{c(fg)}=\sqrt{c(f)c(g)}$ for all $f,g\in S$. By Rush's
criterion \cite[Thm.~1.2]{Ru-content} (see also
\cite[Prop.~2.3(5)]{nmeSh-OR2}), this holds exactly when $\fp S$ is prime or
equal to $S$ for every prime $\fp$ of $R$. An Ohm--Rush algebra is
\emph{semicontent} \cite[Def.~2.2]{nmeSh-OR2} if it is faithfully flat and, for every multiplicatively closed $W\subseteq R$ and
all $f,g\in S$ with $c(f)_W=R_W$, one has $c(fg)_W=c(g)_W$.

A faithfully flat Ohm--Rush algebra is \emph{Gaussian} if $c(fg)=c(f)c(g)$ for all
$f,g\in S$. Power-content algebras \cite[Def.~4.2]{nmeSh-OR3} are recalled in
Remark~\ref{rem:power}, McCoy algebras in Remark~\ref{rem:mccoy}, and
pseudo-content algebras are defined in Definition~\ref{def:pseudo}.

Two standard facts about a flat Ohm--Rush $R$-module $S$ are used throughout.
\begin{itemize}
  \item \emph{Contents localize.} For multiplicatively closed $W\subseteq R$, $S_W$ is Ohm--Rush over $R_W$ and
  $c_W(h/w)=c(h)_W$ \cite[Thm.~3.1]{OhmRu-content} (see also
  \cite[Prop.~2.3(3)]{nmeSh-OR2}).
  \item \emph{Contents are finitely generated.} From $h\in c(h)S$, write
  $h=\sum a_is_i$ with finitely many $a_i\in c(h)$. Then
  $h\in(a_1,\dots,a_k)S$, so $c(h)=(a_1,\dots,a_k)$.
\end{itemize}

With these facts the conditions become containments of contents. An
Ohm--Rush algebra $R\to S$ satisfying the hypothesis in the table below has
the property exactly when, for all $f,g\in S$, the condition holds for some
$n\geq1$ depending on $f$ and $g$ (and on $m$).
\begin{center}
\small
\renewcommand{\arraystretch}{1.3}
\begin{tabular}{llr@{\;}c@{\;}l}
\hline
Property & Hypothesis & \multicolumn{3}{c}{Condition}\\
\hline
Gaussian & faithfully flat & $c(f)\,c(g)$ & $=$ & $c(fg)$\\
content & faithfully flat & $c(f)^n\,c(g)$ & $=$ & $c(f)^{n-1}\,c(fg)$\\
semicontent & faithfully flat & $c(f)^n\,c(g)$ & $\subseteq$ & $c(fg)$\\
weak content & none & $\bigl(c(f)\,c(g)\bigr)^n$ & $\subseteq$ & $c(fg)$\\
pseudo-content & none & $c(f^n)\,c(g)$ & $\subseteq$ & $c(fg)$\\
power-content & none & $c(f)^n$ & $\subseteq$ & $c(f^m)$\quad for each $m\geq1$\\
\hline
\end{tabular}
\end{center}
The weak content row holds because $c(fg)\subseteq c(f)c(g)$ and $c(f)c(g)$ is
finitely generated. For semicontent, if $c(f)^nc(g)\subseteq c(fg)$ and
$c(f)_W=R_W$, localizing gives $c(g)_W\subseteq c(fg)_W\subseteq c(g)_W$;
conversely, the finitely generated module $c(g)/c(fg)$ vanishes at every prime
not containing $c(f)$, so a power of $c(f)$ kills it. For power-content,
\cite[Def.~4.2]{nmeSh-OR3} with $J=(f^m)$ gives $c(f)\subseteq\sqrt{c(f^m)}$;
conversely, if $I$ is radical and $f^m\in IS$, then $c(f)^n\subseteq I$, so
$c(f)\subseteq I$ and $f\in IS$, and \cite[Lemma~4.3]{nmeSh-OR3} applies. The
table shows content $\Rightarrow$ semicontent $\Rightarrow$ weak content
$\Rightarrow$ power-content (the last by induction on $m$), and semicontent
$\Rightarrow$ pseudo-content, because $c(f^n)\subseteq c(f)^n$.

\subsection*{Free modules}

Let $A$ be a ring, $B$ a nonzero $A$-algebra that is free as an $A$-module,
$R$ an $A$-algebra and $S=R\otimes_AB$. Choose a basis
$\{e_\lambda:\lambda\in\Lambda\}$ of $B$ over $A$. This applies whenever $A$ is
a field. Since $\otimes$ commutes with direct
sums, $S=R\otimes_A B$ is a free $R$-module with basis $\{1\otimes e_\lambda\}$.
So every $h\in S$ has a unique expression $h=\sum_\lambda r_\lambda\otimes e_\lambda$,
with $r_\lambda\in R$ and only finitely many nonzero. Call the $r_\lambda$ the
\emph{coordinates} of $h$.

\begin{lemma}\label{lem:coords}
For an ideal $I$ of $R$, $h\in IS$ if and only if every coordinate of $h$ lies
in $I$. Hence $c(h)=(r_\lambda:\lambda\in\Lambda)$, and $h\in c(h)S$.
\end{lemma}

\begin{proof}
$IS$ is the set of finite sums $\sum_t x_t h_t$ with $x_t\in I$ and $h_t\in S$.
Expanding each $h_t$ in the basis shows that every element of $IS$ has all its
coordinates in $I$. Conversely, if all $r_\lambda\in I$, then
$h=\sum_\lambda r_\lambda(1\otimes e_\lambda)\in IS$. So the ideals $I$ with
$h\in IS$ are exactly those containing all $r_\lambda$, and their intersection is
$(r_\lambda)$. That ideal is itself one of them, so $h\in c(h)S$.
\end{proof}

\begin{corollary}\label{cor:ff}
$S$ is a faithfully flat Ohm--Rush $R$-algebra.
\end{corollary}

\begin{proof}
$S$ is free, hence flat. For an $R$-module $M$, $M\otimes_R S\cong M^{(\Lambda)}$
is zero only when $M=0$, because $\Lambda\neq\emptyset$ \textup{(}as
$B\neq0$\textup{)}. So $S$ is faithfully flat. Lemma~\ref{lem:coords} gives the
Ohm--Rush property.
\end{proof}

Lemma~\ref{lem:coords} and Corollary~\ref{cor:ff} are standard: content is well
understood for free modules, where it is the ideal generated by the
coordinates. These facts are used in \cite{nmeSh-OR2}, for instance in the proofs
of Prop.~4.8 and Prop.~6.8 and in Example~6.7. They are included here to keep
the paper self-contained.

\subsection*{Mittag-Leffler modules}

\begin{itemize}
  \item A flat $A$-module $M$ is Mittag-Leffler exactly when it is
  \emph{intersection flat}: $(\bigcap U_\alpha)\otimes M=\bigcap(U_\alpha\otimes
  M)$ inside $L\otimes M$ for every finitely generated module $L$ and every
  family of submodules $U_\alpha\subseteq L$. Then $M\otimes_AR$ is intersection
  flat over $R$ for every $A$-algebra $R$, and in particular Ohm--Rush
  \cite[Thm.~4.3.1 and Cor.~3.4.20]{DET-MLiflat}.
  For flat $M$, being Mittag-Leffler is equivalent to $M\otimes_AR$ being
  Ohm--Rush over $R$ for every $A$-algebra $R$
  (Proposition~\ref{prop:picavet} below).
  \item Over a local ring $A$, every finite subset of a flat Mittag-Leffler
  module $M$ lies in a pure submodule that is free of finite rank. This is
  \cite[Part~II, Prop.~2.1.9(i)]{GrRa-platitude}, applied
  to a map $A^n\to M$ whose image contains the subset; the map has a
  stabilizer, as that proposition requires, because $M$ is Mittag-Leffler.
  \item Over a field $K$, a $K$-algebra $C$ is content exactly when it is a
  domain. If $f,g\neq0$ then $c(f)=c(g)=K$, so Dedekind--Mertens gives
  $c(fg)=K$ and $fg\neq0$.
\end{itemize}

\begin{proposition}[Picavet]\label{prop:picavet}
Let $P$ be a flat module over a ring $A$. The following are equivalent:
\begin{enumerate}[label=\textup{(\arabic*)}]
  \item $P$ is Mittag-Leffler.
  \item $P\otimes_AR$ is Ohm--Rush over $R$ for every $A$-algebra $R$.
  \item $P\otimes_AS$ is Ohm--Rush over $S$ for every square-zero extension
  $S=A\ltimes A^n$ with $n\geq1$.
\end{enumerate}
\end{proposition}

\begin{proof}
(1)$\Rightarrow$(2) is the first bullet above, and (2)$\Rightarrow$(3) is
clear. Assume (3). By \cite[Part~II, Prop.~2.1.8]{GrRa-platitude} (see also
\cite[Tag~059S]{stacks-project}), it suffices to show that for every $n$ and
every $x\in L\otimes P$, where $L=A^n$, there is a smallest submodule
$T\subseteq L$ with $x\in T\otimes P$. Here $T\otimes P$ is a submodule of
$L\otimes P$ because $P$ is flat. Put $S=A\ltimes L$, $P'=P\otimes_AS$ and
$y=(0,x)$.
\begin{itemize}
  \item \emph{The module structure.} As an $A$-module
  $P'=P\oplus(L\otimes P)$, and $(a,\ell)\cdot(p,z)=(ap,\,az+\ell\otimes p)$.
  \item \emph{The key identity.} For a submodule $T\subseteq L$,
  $J_T=0\oplus T$ is an ideal of $S$, and $(0,t)\cdot(p,z)=(0,t\otimes p)$. So
  $J_T\cdot P'=0\oplus(T\otimes P)$, and $y\in J_T\cdot P'$ exactly when
  $x\in T\otimes P$.
  \item \emph{The content of $y$.} Taking $T=L$ gives $c_S(y)\subseteq J_L$.
  Every ideal of $S$ inside $0\oplus L$ is $J_Q$ for the $A$-submodule
  $Q=\{l:(0,l)\in c_S(y)\}$, so $c_S(y)=J_Q$.
  \item \emph{Minimality.} Since $P'$ is Ohm--Rush over $S$,
  $y\in J_Q\cdot P'$, so $x\in Q\otimes P$. If $x\in T\otimes P$, then
  $y\in J_T\cdot P'$, so $J_Q\subseteq J_T$ and $Q\subseteq T$.
\end{itemize}
So $Q$ is the smallest submodule of $L$ with $x\in Q\otimes P$.
\end{proof}

\begin{remark}\label{rem:picavet}
Picavet \cite[Prop.~6]{Pic-contenu} states the equivalence of (1) and (2). It
is reported in \cite{DET-MLiflat}, just before Cor.~4.3.16, that, when
contacted in 2021, Picavet no longer believed some parts of his proof; that
paper proves the
equivalence only over Noetherian local rings and leaves the general case open
\cite[Remark~4.3.17]{DET-MLiflat}. The contested step is the last sentence of
the first paragraph of his proof (p.~2244): the preimage in $L$ of the content
of $(0,x)$ is the smallest submodule $T\subseteq L$ with $x\in T\otimes P$. The
proof above shows that this step is correct, since that preimage is the module
$Q$, so Picavet was right all along. He relied on the equivalence himself in
later work \cite[Rem.~3.7 and proof of Prop.~4.8]{Pic-endoplats}. Flatness enters only to identify the image of $T\otimes P$ in
$L\otimes P$ with $T\otimes P$. The same appeal to
\cite[Part~II, Prop.~2.1.8]{GrRa-platitude} ends the proof of
(3)$\Rightarrow$(1) in \cite[Thm.~4.3.1]{DET-MLiflat}. In particular,
conditions (1)--(3) of \cite[Cor.~4.3.16]{DET-MLiflat} are equivalent without
the Noetherian local hypothesis, which answers
\cite[Remark~4.3.17]{DET-MLiflat} positively.
\end{remark}

\section{Conditions over the points of \texorpdfstring{$\operatorname{Spec}R$}{Spec R}}\label{sec:pointwise}

Each condition in this section is a condition on the fibers
$S\otimes_R\kappa(\fp)$ over the points $\fp$ of $\operatorname{Spec}R$. For a
faithfully flat Ohm--Rush algebra, weak content asks for fibers that are
domains (Rush's criterion), pseudo-content for fibers whose zero-divisors are
nilpotent (Proposition~\ref{prop:pseudo}), and power-content for reduced fibers
(Remark~\ref{rem:power}). A nonzero ring is a domain exactly
when its zero-divisors are nilpotent and it is reduced, and correspondingly
weak content is pseudo-content plus power-content
(Proposition~\ref{prop:wcpp}).

The section first shows that a faithfully flat weak content algebra is
semicontent, over any base (Theorem~\ref{thm:ws}), and that primary ideals then
extend to primary ideals (Corollary~\ref{cor:primary}). It next introduces
pseudo-content, describes it by fibers (Proposition~\ref{prop:pseudo}), and
applies it to the Frobenius: Frobenius Ohm--Rush rings make $F_*R$
pseudo-content in the Noetherian case (Propositions~\ref{prop:frob}
and~\ref{prop:noethFOR}) but not in general (Example~\ref{ex:prodFOR}). It ends
with power-content and the decomposition of weak content.

\subsection*{Weak content implies semicontent}

Every faithfully flat weak content algebra is semicontent, over any base ring.
The Noetherian case is \cite[Cor.~4.3]{nmeSh-OR2}; we left the general case 
open in the abstract of that paper.

\begin{lemma}\label{lem:ws}
Let $(R,\fm)$ be a local ring, $R\to S$ a flat Ohm--Rush algebra, and $f\in S$
an element whose image in $S/\fm S$ is a nonzerodivisor. Then $c(fg)=c(g)$ for
every $g\in S$. This applies when $\fm S$ is prime and $c(f)=R$.
\end{lemma}

\begin{proof}
For the last sentence: if $\fm S$ is prime and $c(f)=R$, then $f\notin\fm S$,
since otherwise $c(f)\subseteq\fm$. So the image of $f$ is a nonzero element of
the domain $S/\fm S$.

For the main claim, put $I=c(g)$ and $J=c(fg)$. Then $J\subseteq c(f)c(g)\subseteq I$, and $I$ is finitely
generated, so by Nakayama it suffices to show $I=J+\fm I$. Write
$\kappa=R/\fm$, $\bar S=S/\fm S$ and $V=I/\fm I$. By flatness
$IS\cong I\otimes_RS$, so there is an isomorphism of $S$-modules
\[
  IS/\fm IS\;\cong\;(I/\fm I)\otimes_RS\;=\;V\otimes_\kappa\bar S.
\]
Under it, for an ideal $\fa$ with $\fm I\subseteq \fa\subseteq I$, the image of
$\fa S$ is $(\fa/\fm I)\otimes\bar S$. By hypothesis the image $\bar f$ of $f$ in
$\bar S$ is a nonzerodivisor. Let $\bar g$ be the image of $g$ in
$V\otimes\bar S$; then the image of $fg$ is $\bar f\cdot\bar g$.

Suppose $J+\fm I\neq I$. Choose a nonzero $\kappa$-linear map
$\lambda\colon V\to\kappa$ vanishing on the image of $J$. Let $\fa$ be the ideal
with $\fm I\subseteq \fa\subseteq I$ and $\fa/\fm I=\ker\lambda$, so
$J\subseteq \fa\subsetneq I$. The map
$\varphi=\lambda\otimes\id\colon V\otimes\bar S\to\bar S$ is $\bar S$-linear
with kernel $(\ker\lambda)\otimes\bar S$.
\begin{itemize}
  \item Since $fg\in JS\subseteq \fa S$, its image lies in
  $(\ker\lambda)\otimes\bar S$, so
  $\bar f\cdot\varphi(\bar g)=\varphi(\bar f\bar g)=0$. As $\bar f$ is a
  nonzerodivisor on $\bar S$, $\varphi(\bar g)=0$.
  \item So $\bar g$ lies in $(\ker\lambda)\otimes\bar S$, the image of $\fa S$.
  Then $g\in \fa S+\fm IS=\fa S$, and so $I=c(g)\subseteq \fa\subsetneq I$, a
  contradiction.\qedhere
\end{itemize}
\end{proof}

\begin{theorem}\label{thm:ws}
Every faithfully flat weak content algebra $R\to S$ is semicontent.
\end{theorem}

\begin{proof}
Fix $W$ and $f,g\in S$ with $c(f)_W=R_W$. Let $\fp$ be a prime of $R$ disjoint
from $W$. Contents localize: $S_\fp$ is flat Ohm--Rush over $R_\fp$ with
$c(h/1)=c(h)_\fp$ \cite[Prop.~2.3(3)]{nmeSh-OR2}, so $c(f/1)=R_\fp$. The ideal $\fp S$ is
prime, by Rush's criterion and faithful flatness. It misses $R\setminus\fp$: if
$r\in R\setminus\fp$ lay in $\fp S$, then $rR=r\,c(1)=c(r)\subseteq\fp$, using
\cite[Prop.~2.3(2)]{nmeSh-OR2} and $c(1)=R$. So $\fp S_\fp$ is prime, and Lemma~\ref{lem:ws} gives
$c(fg)_\fp=c(g)_\fp$. The $R_W$-ideals $c(fg)_W$ and $c(g)_W$ therefore agree
after localizing at every maximal ideal of $R_W$, so they are equal.
\end{proof}

In terms of the table in Section~\ref{sec:defs}, Theorem~\ref{thm:ws} says that
for a faithfully flat Ohm--Rush algebra the power on $c(g)$ can be dropped:
if $\bigl(c(f)c(g)\bigr)^n\subseteq c(fg)$ always holds for some $n$, then so
does $c(f)^nc(g)\subseteq c(fg)$.

Theorem~\ref{thm:ws} also removes the Noetherian hypothesis from part of
\cite[Thm.~6]{nme-McCoy}: for a faithfully flat Ohm--Rush
algebra, being weak content, being semicontent, and being residually McCoy for
prime (or radical) ideals are equivalent over any base.

\begin{corollary}[Primary ideals]\label{cor:primary}
Let $R\to S$ be a faithfully flat weak content algebra, and let $Q$ be a
$\fp$-primary ideal of $R$. Then $QS$ is $\fp S$-primary. If
$I=Q_1\cap\dots\cap Q_k$ is an irredundant primary decomposition with distinct
radicals, then so is $IS=Q_1S\cap\dots\cap Q_kS$. If $R$ is Noetherian, then
$\ell(S_{\fp S}/QS_{\fp S})=\ell(R_\fp/Q_\fp)$. Conversely, over any
ring, a faithfully flat Ohm--Rush algebra in which $QS$ is $\fp S$-primary for
every $\fp$-primary ideal $Q$ is weak content.
\end{corollary}

\begin{proof}
By \cite[Prop.~2.5]{nmeSh-OR2}, $QS$ is primary when $S$ is semicontent, and $S$ is semicontent by Theorem~\ref{thm:ws}. Its radical is
$\fp S$: this ideal is prime by Rush's criterion and faithful flatness, it
contains $QS$, and each element of $\fp$ has a power in $Q$. Finite
intersections commute with flat base change, so $IS=\bigcap Q_iS$. Faithful
flatness gives $JS\cap R=J$ for every ideal $J$, so the primes $\fp_iS$ are
distinct, and contracting an inclusion $\bigcap_{i\neq j}Q_iS\subseteq Q_jS$
would give $\bigcap_{i\neq j}Q_i\subseteq Q_j$. As for lengths, $R_\fp\to S_{\fp
S}$ is a flat local map whose closed fiber $(S/\fp S)_{\fp S}$ is a field, so
tensoring a composition series of $R_\fp/Q_\fp$ gives one of $S_{\fp S}/QS_{\fp
S}$ of the same length. For the converse, take
$Q=\fp$. Then $\fp S$ is primary and equal to its radical, so it is prime, and
Rush's criterion applies.
\end{proof}

Rush \cite[\S1]{Ru-content} lists the above properties as additional properties of content algebras.
Corollary~\ref{cor:primary} shows that faithfully flat weak content algebras
already have them, so they do not separate content from weak content; the
examples of Section~\ref{sec:examples} do.

In the converse it is not enough that every $QS$ be primary, even over a field
$k$. The only primary ideal of $k$ is $0$, and $0$ is primary in
$S=k[\varepsilon]/(\varepsilon^2)$, but $S$ is not a domain, so it is not weak
content. Part~II notes that \cite[Prop.~2.7]{nmeSh-OR} is misstated and
restates it as \cite[Prop.~2.5]{nmeSh-OR2}. In the converse there, the two
hypotheses, that prime ideals extend to prime ideals and that primary ideals
extend to primary ideals, must be taken together. This example satisfies the
second over the Noetherian ring $k$, but it is not semicontent.
So the condition that primary ideals extend to primary ideals is strictly
weaker than weak content. Phrasing it in terms of contents leads to the
following definition.

\subsection*{Pseudo-content}
\begin{defn}\label{def:pseudo}
A ring map $R\to S$ is \emph{pseudo-content} if it is Ohm--Rush, and
for all $f,g\in S$ there is an integer $n\geq1$ with
\[
  c(f^n)\,c(g)\subseteq c(fg).
\]
\end{defn}

\begin{proposition}\label{prop:pseudo}
Let $R\to S$ be flat and Ohm--Rush. The following are equivalent:
\begin{enumerate}[label=\textup{(\arabic*)}]
  \item $S$ is a pseudo-content $R$-algebra.
  \item For every primary ideal $Q$ of $R$, either $QS=S$ or $QS$ is primary.
  \item For every prime $\fp$ of $R$, either $\fp S=S$ or $\fp S$ is primary.
  \item For every prime $\fp$ of $R$, every zero-divisor of
  $S\otimes_R\kappa(\fp)$ is nilpotent.
\end{enumerate}
The implication \textup{(1)}$\Rightarrow$\textup{(2)} holds even if $S$ is not
flat. If $S$ is faithfully flat, then $QS\neq S$ for every proper ideal $Q$, so the
first alternative in \textup{(2)} and \textup{(3)} does not occur.
\end{proposition}

\begin{proof}
The last sentence holds because faithful flatness gives $QS\cap R=Q$.

(1)$\Rightarrow$(2). Let $Q$ be primary with $QS\neq S$, and let $f,g\in S$
with $fg\in QS$ and $g\notin QS$. Then $c(fg)\subseteq Q$, so
$c(f^n)c(g)\subseteq Q$ for some $n$. Since $g\in c(g)S$, we have
$c(g)\not\subseteq Q$. Pick $a\in c(g)\setminus Q$. Then $ab\in Q$ for every
$b\in c(f^n)$, so $c(f^n)\subseteq\sqrt Q$ because $Q$ is primary. As
$c(f^n)$ is finitely generated, $c(f^n)^N\subseteq Q$ for some $N$. Since
$c(hh')\subseteq c(h)c(h')$ for all $h,h'\in S$, this gives
$c(f^{nN})\subseteq c(f^n)^N\subseteq Q$, and so $f^{nN}\in c(f^{nN})S\subseteq QS$.
Hence $QS$ is primary. This step uses only the Ohm--Rush property.

(2)$\Rightarrow$(3) holds because prime ideals are primary.

(3)$\Leftrightarrow$(4). Fix $\fp$, and put $C=S/\fp S$ and
$D=S\otimes_R\kappa(\fp)$, the localization of $C$ at the image of
$R\setminus\fp$. Since $C$ is flat over the domain $R/\fp$, the elements of
$R\setminus\fp$ are nonzerodivisors on $C$, so $C$ embeds in $D$, and $D=0$
exactly when $\fp S=S$. Suppose $\fp S$ is primary. If $(b/s)(b'/t)=0$ in $D$
with $b'/t\neq0$, then $ubb'=0$ in $C$ for some $u\in R\setminus\fp$, and
$ub'\neq0$. So $b$ is a zero-divisor of $C$, hence nilpotent, and so is $b/s$.
Conversely, suppose (4) holds and $\fp S\neq S$. A zero-divisor of $C$ is a
zero-divisor of $D$, because $C\subseteq D$, so it is nilpotent in $D$ and
hence in $C$. So $\fp S$ is primary.

(4)$\Rightarrow$(1). Fix $f,g\in S$.
\begin{itemize}
  \item \emph{A local statement.} Let $\fp$ be a prime of $R$ with
  $c(f^n)\not\subseteq\fp$ for every $n$. Then $f^n\notin\fp S$ for every $n$.
  As $S/\fp S$ embeds in $S\otimes_R\kappa(\fp)$, the image of $f$ there is not
  nilpotent, so by (4) it is a nonzerodivisor. Contents localize, so $S_\fp$ is
  flat and Ohm--Rush over $R_\fp$ with $c(h/1)=c(h)_\fp$, and its closed fiber is
  $S\otimes_R\kappa(\fp)$. Lemma~\ref{lem:ws} gives $c(fg)_\fp=c(g)_\fp$.
  \item \emph{Globalizing.} Let $J=(c(fg):c(g))$. If $\fp\supseteq J$, then
  $c(fg)_\fp\neq c(g)_\fp$. Otherwise each of the finitely many generators $a_i$
  of $c(g)$ has $s_ia_i\in c(fg)$ for some $s_i\notin\fp$, and the product of the
  $s_i$ lies in $J\setminus\fp$. By the local statement, every prime containing
  $J$ contains some $c(f^n)$:
  \[
    V(J)\subseteq\bigcup_{n\geq1}V(c(f^n)).
  \]
  The union is increasing, because $c(f^{n+1})\subseteq c(f^n)c(f)\subseteq
  c(f^n)$. Each $V(c(f^n))$ is open in the constructible topology, since
  $c(f^n)$ is finitely generated, and $V(J)$ is closed, hence quasi-compact in
  that topology \cite[Tag~0901]{stacks-project}. So $V(J)\subseteq V(c(f^n))$ for
  a single $n$, that is, $c(f^n)\subseteq\sqrt J$. As $c(f^n)$ is finitely
  generated, some $N$ has $c(f^{nN})\subseteq c(f^n)^N\subseteq J$, that is,
  $c(f^{nN})\,c(g)\subseteq c(fg)$.\qedhere
\end{itemize}
\end{proof}

\begin{proposition}\label{prop:wcpseudo}
Every flat weak content algebra is pseudo-content. The algebra
$k\to k[\varepsilon]/(\varepsilon^2)$ over a field $k$ is pseudo-content but not
weak content.
\end{proposition}

\begin{proof}
By Rush's criterion, $\fp S$ is prime or equal to $S$ for every prime $\fp$ of
$R$, so condition (3) of Proposition~\ref{prop:pseudo} holds. For the example,
$S=k[\varepsilon]/(\varepsilon^2)$ is free over $k$, hence faithfully flat and
Ohm--Rush. The only prime of $k$ is $0$, and $0$ is primary in $S$ because the
zero-divisors of $S$ are the multiples of $\varepsilon$, which are nilpotent. But
$0$ is not prime in $S$, so $S$ is not weak content, as noted after
Corollary~\ref{cor:primary}.
\end{proof}

So Proposition~\ref{prop:pseudo}, (1)$\Leftrightarrow$(2), identifies the
condition in the converse of Corollary~\ref{cor:primary}, that every $QS$ be
primary, with pseudo-content.

The Frobenius endomorphism gives examples over regular rings. For a ring $R$ of
prime characteristic $p$, write $F_*R$ for $R$ regarded as an $R$-algebra
through $F\colon R\to R$, $r\mapsto r^p$. For an ideal $I$ of $R$, the extension
$I\cdot F_*R$ is the Frobenius power $I^{[p]}$, generated by the $p$-th powers of
the elements of $I$.

\begin{proposition}\label{prop:frob}
Let $R$ be a ring of prime characteristic $p$. If $F_*R$ is flat and
Ohm--Rush, then it is a pseudo-content $R$-algebra. If $R$ is Noetherian,
then $F_*R$ is pseudo-content if and only if it is Ohm--Rush. However, $F_*R$ is never a weak content $R$-algebra when $R$ is Noetherian of positive dimension.
\end{proposition}

\begin{proof}
Let $\fp$ be a prime of $R$. Inverting the $p$-th powers of the elements of
$R\setminus\fp$ is the same as inverting those elements, so the fiber of
$F_*R$ over $\fp$ is the ring $R_\fp/\fp^{[p]}R_\fp$. Every $x\in\fp R_\fp$ has
$x^p\in\fp^{[p]}R_\fp$, so $\fp R_\fp/\fp^{[p]}R_\fp$ is a nil ideal, and the
quotient by it is the field $\kappa(\fp)$. So the fiber is a local ring whose
maximal ideal is nil. Each of its elements is a unit or nilpotent, and in
particular every zero-divisor is nilpotent. Proposition~\ref{prop:pseudo} now
gives the first statement. For the second, a pseudo-content algebra is
Ohm--Rush by definition, and the converse for Noetherian $R$ is
Proposition~\ref{prop:noethFOR} below.

Suppose $R$ is Noetherian of positive dimension, and let $\fp$ be a prime of
positive height. Then $\fp R_\fp$ is a nonzero finitely generated ideal, so by
Nakayama, $\fp^{[p]}R_\fp\subseteq\fp^2R_\fp\neq\fp R_\fp$. Hence
$\fp^{[p]}\neq\fp$. Since $\sqrt{\fp^{[p]}}=\fp$, the ideal $\fp^{[p]}$ is not
prime, so Rush's criterion shows that $F_*R$ is not weak content.
\end{proof}

The first part of the proof uses only that every element of a fiber has its
$p$-th power in the residue field below. The same holds for the relative
Frobenius $F_{S/R}\colon S^{(p)}=F_*R\otimes_RS\to S$ of any map $R\to S$ of
rings of characteristic $p$, since $s^p=F_{S/R}(1\otimes s)$. So if $F_{S/R}$
is flat and Ohm--Rush, then $S$ is a pseudo-content $S^{(p)}$-algebra by
Proposition~\ref{prop:pseudo}. This
holds whenever $R\to S$ is b-nil formally smooth in the sense of Datta and
Olander, for then $S$ is a projective $S^{(p)}$-module
\cite[Prop.~3.9]{DaOl-bnil}. The first statement of
Proposition~\ref{prop:frob} is the case of the map $\mathbb{F}_p\to R$.

Datta, Epstein, Schwede and Tucker \cite[Def.~3.1.1]{DEST1} call $R$
\emph{Frobenius Ohm--Rush} (FOR) if $F_*R$ is Ohm--Rush, and
\emph{F-intersection flat} if $F_*R$ is intersection flat. The second implies the
first, and both are implied by a third condition, FORT
\cite[Thm.~3.1.3(4)]{DEST1}. None of the definitions assumes that $R$ is
regular. A reduced Noetherian FOR ring is regular by \cite{nme-regbracket}, and
a FOR domain has flat Frobenius even if it is not Noetherian
\cite[Rem.~3.2.2]{DEST1}. So by Proposition~\ref{prop:frob}, $F_*R$ is
pseudo-content whenever $R$ is a FOR domain.

Without reducedness, $F_*R$ can be pseudo-content without $R$ being regular.
Let $k$ be a field of characteristic $p$ and $R=k[x]/(x^2)$, as in
\cite[Ex.~7]{nme-regbracket}. The only ideals of $R$ are $0$, $(x)$, and $R$, which form a finite chain. Thus, every
family of ideals contains its intersection, and every $R$-module is Ohm--Rush.
As $(x)^{[p]}=0$, every nonzero $s\in F_*R$ has $c(s)=R$. For any $f,g \in R$, if $f$ is a unit then $c(f)=R$ and $(fg)=(g)$, so that $c(f)c(g) = c(g) = c(fg)$.  Otherwise $f\in (x)$, so that $f^2=0$, and $c(f^2)c(g) = 0 \subseteq c(fg)$. Thus, $F_*R$ is pseudo-content. However, it is
not flat, since $R$ is not regular. So $R$ is FOR but not F-intersection flat,
because intersection flat modules are flat \cite[Rem.~4.2.3(b)]{DET-MLiflat},
and not FORT, because FORT rings are Frobenius split and hence reduced
\cite[Rem.~3.2.1(a)]{DEST1}. Among regular rings, FOR is already strictly
weaker than F-intersection flatness \cite[Thm.~3.1.3(4)]{DEST1}; for nonreduced
rings, it does not even give a flat Frobenius. For Noetherian rings, Artinian
factors like this one are the only way a FOR ring can fail to be regular.

\begin{lemma}\label{lem:FORlocal}
Let $(R,\fm)$ be a local ring of prime characteristic $p$ in which
$(b^p)\cap(c^p)=((b)\cap(c))^{[p]}$ for all $b,c\in R$. If $y^p=0$ and
$b\in\fm$ is not nilpotent, then $y\in bR$. If moreover $R$ is Noetherian of
positive dimension, then $R$ is reduced.
\end{lemma}

\begin{proof}
Let $c=b+y$, so that $c^p=b^p$, and let $I=((c):b)$. Then $(b)\cap(c)=bI$, so
$b^p\in(b^p)\cap(c^p)=(bI)^{[p]}=b^pI^{[p]}$. If $I\subseteq\fm$, then
$b^p=b^p\lambda$ with $\lambda\in\fm$, so $b^p=0$, which is impossible. Hence
$b\in(c)$, say $b=r(b+y)$. If $r\in\fm$, then $b=(1-r)^{-1}ry$ is nilpotent,
which is impossible. So $r$ is a unit, and $y=(r^{-1}-1)b\in bR$.

Now let $R$ be Noetherian of positive dimension. Then $\fm$ is not a minimal
prime, so by prime avoidance some $b\in\fm$ lies outside every minimal prime.
Each $b^k$ is a non-nilpotent element of $\fm$, so every $y$ with $y^p=0$ lies
in $\bigcap_kb^kR\subseteq\bigcap_k\fm^k=0$, by Krull's intersection theorem.
If $x\neq0$ were nilpotent, with $e$ the smallest positive integer with $x^{p^e}=0$, then
$y=x^{p^{e-1}}$ would be a nonzero element with $y^p=0$, contradicting the above. Thus, $R$ is reduced.
\end{proof}

\begin{proposition}\label{prop:noethFOR}
Let $R$ be a Noetherian FOR ring. Then $R\cong R_0\times A_1\times\dots\times
A_k$, where $R_0$ is regular and each $A_i$ is an Artinian local ring. In
particular, $F_*R$ is a pseudo-content $R$-algebra.
\end{proposition}

\begin{proof}
Since $I\cdot F_*R=I^{[p]}$, finite intersections of ideals of $R$ commute with
bracket powers, and so do those of every localization of $R$, because every
ideal of $R_\fm$ is extended from $R$. Let $\fm$ be a maximal ideal. If
$\dim R_\fm\geq1$, then $R_\fm$ is reduced by Lemma~\ref{lem:FORlocal}, hence
regular \cite[Thm.~1]{nme-regbracket}. If $\dim R_\fm=0$, then $\fm$ is a
minimal prime, and $\{\fm\}$ is open in $\operatorname{Spec}R$, since its
complement is the union of the finitely many $V(P)$ for the other minimal
primes $P$. So $R\cong R_e\times R_{1-e}$ for an idempotent $e$ with
$\operatorname{Spec}R_e=\{\fm\}$ \cite[Tag~00EM]{stacks-project}. As $R_e$ is
local with maximal ideal $\fm R_e$, it equals its localization $R_\fm$. So
$R_\fm$ is an Artinian local factor of $R$. Splitting off these
finitely many factors leaves a ring $R_0$ whose localizations at maximal ideals
are all regular, so $R_0$ is regular.

Contents and bracket powers are computed factor by factor, so each factor is
FOR. On $R_0$ the Frobenius is flat by Kunz's theorem \cite{Kunz-regp}, so
$F_*R_0$ is pseudo-content by Proposition~\ref{prop:frob}. In $A_i$ every
element $f$ is a unit or nilpotent. If $f$ is a unit, then $c(f)=A_i$ and
$(fg)=(g)$, so $c(f)c(g)=c(fg)$; if $f^n=0$, then $c(f^n)c(g)=0$. So $F_*A_i$
is pseudo-content. Since $c(f^{n+1})\subseteq c(f^n)$, the largest of the
exponents needed in the factors works for $R$.
\end{proof}

Conversely, a finite product of FOR rings is FOR. An Artinian ring is FOR as
soon as finite intersections of its ideals commute with bracket powers, because
every intersection of ideals in it equals a finite one. So
Proposition~\ref{prop:noethFOR} reduces the problem raised in
\cite[Rem.~8]{nme-regbracket}, of characterizing the Noetherian rings whose
Frobenius is Ohm--Rush, to Artinian local rings. Without the Noetherian
hypothesis, the conclusion fails.

\begin{example}\label{ex:prodFOR}
Let $k$ be a field of characteristic $p$, and let
$R=\prod_{n\geq1}A_n$ with $A_n=k[x]/(x^n)$. Then $R$ is FOR, but $F_*R$ is
not pseudo-content.
\end{example}

\begin{proof}
Every $s\in R$ is a unit times an element with components $x^{a_n}$, where
$0\leq a_n\leq n$. Let $b\in R$ have components $x^{\lfloor a_n/p\rfloor}$
where $a_n<n$, and $0$ where $a_n=n$. Then $s\in(bR)^{[p]}$. Suppose that
$s\in I^{[p]}$, say $s=\sum_{j=1}^ru_jh_j^p$ with $h_j\in I$. The ideals of
$A_n$ form a chain, so the components of $h_1,\dots,h_r$ in $A_n$ generate an
ideal $(x^{e_n})$ that is generated by one of them, say by that of $h_{j(n)}$.
Where $a_n<n$ we have $pe_n\leq a_n$, so the component of $b$ is $t_n$ times
that of $h_{j(n)}$ for some $t_n\in A_n$. Let $\epsilon_j\in R$ be the
idempotent supported on $\{n:a_n<n,\ j(n)=j\}$, and $t=(t_n)$. Then
$b=\sum_j\epsilon_jth_j\in I$. So $c(s)=bR$, and $F_*R$ is Ohm--Rush.

Now let $f$ and $g$ have components $x$ and $x^{n-1}$. Then $fg=0$, so
$c(fg)=0$. By the first paragraph, for $m\geq1$, $c(f^m)$ is generated by the element with components
$x^{\lfloor m/p\rfloor}$ for $n>m$ and $0$ for $n\leq m$, and $c(g)$ by the
element with components $x^{\lfloor(n-1)/p\rfloor}$. Their product has
component $x^{\lfloor m/p\rfloor+\lfloor(n-1)/p\rfloor}\neq0$ in $A_n$ for all
large $n$. So $c(f^m)c(g)\neq0=c(fg)$ for every $m$.
\end{proof}

Here $f$ is not nilpotent, although each of its components is. A finite product
of Artinian local rings, as in Proposition~\ref{prop:noethFOR}, has no such
elements.

A flat Frobenius is faithfully flat, because $F$ induces a bijection on
$\operatorname{Spec}R$. So $F_*R$ is pseudo-content but not weak content
whenever $R$ is a regular ring of positive dimension with $F_*R$ Ohm--Rush.
This is the case in the following situations.
\begin{itemize}
  \item $R$ is F-finite. Then $F_*R$ is finitely generated and flat, hence
  projective. A direct summand $M$ of a free module $P$ is Ohm--Rush, since
  $IM=IP\cap M$ for every ideal $I$.
  \item $R$ is an excellent regular local ring \cite[Thm.~4.1]{KaLyZh-discrat}.
  Condition $(*)$ there asks for a smallest ideal $I$ with
  $\fa\subseteq I^{[p^e]}$, for every ideal $\fa$ and every $e$; for principal
  $\fa$ this is the Ohm--Rush property of $F^e_*R$. See also
  \cite[Thm.~3.1.3(2)]{DEST1}, which gives intersection flatness.
  \item $R$ is a Dedekind domain. Let $V$ be a DVR of characteristic $p$, with
  uniformizer $\pi$ and valuation $v$, and let $0\neq f\in F_*V$. The nonzero
  ideals $I$ with $f\in I\cdot F_*V$ are the $\pi^nV$ with $np\leq v(f)$, so
  there is a smallest one, and it is $c(f)$. Thus each localization of $F_*R$
  at a maximal ideal is Ohm--Rush, and it is faithfully flat by Kunz's theorem,
  $F$ being a local homomorphism. Now apply \cite[Thm.~3.4]{nmeSh-OR3} to
  $F\colon R\to R$ and the Noetherian module $R$ over the target to see that
  $F_*R$ is Ohm--Rush. See also \cite[Cor.~4.1.6]{DEST1}.
\end{itemize}

\subsection*{Power-content}

\begin{remark}[Power-content, geometrically]\label{rem:power}
Following \cite[Def.~4.2]{nmeSh-OR3}, call an Ohm--Rush algebra $R\to S$ \emph{power-content} if
$c(\sqrt J)\subseteq\sqrt{c(J)}$ for every ideal $J$ of $S$. By \cite[Lemma~4.3]{nmeSh-OR3} this holds exactly when $IS$ is radical for every radical ideal $I$
of $R$. Write $\varphi\colon\operatorname{Spec}S\to\operatorname{Spec}R$.
\begin{itemize}
  \item \emph{Reduced subschemes.} Since $S/IS$ is the scheme-theoretic
  preimage $\varphi^{-1}(\operatorname{Spec}R/I)$, power-content says exactly
  that $\varphi$ pulls back reduced closed subschemes to reduced closed
  subschemes. No hypotheses are needed.
  \item \emph{Reduced fibers.} For a flat Ohm--Rush algebra, power-content
  holds exactly when every fiber $S\otimes\kappa(\fp)$ is reduced. If it holds, $S\otimes\kappa(\fp)$ is a localization of
  the reduced ring $S/\fp S$. Conversely, a radical ideal $I$ is the
  intersection of the primes $\fp\supseteq I$, so the Ohm--Rush property gives
  $IS=\bigcap\fp S$. By flatness $S/\fp S$ embeds in the reduced ring
  $S\otimes\kappa(\fp)$, so each $\fp S$ is radical, and hence so is $IS$. This
  is the proof of \cite[Prop.~4.6]{nmeSh-OR3} with ``prime'' replaced by ``radical''.
  For a flat map of Noetherian rings, reduced fibers make $IS$ radical for
  every radical ideal $I$ even without the Ohm--Rush property:
  \cite[Cor.\ to Thm.~23.9]{Mats}, applied to the flat local maps
  $(R/I)_{\fp}\to(S/IS)_{\mathfrak P}$, shows that $S/IS$ is reduced. Here the
  Ohm--Rush property takes the place of the Noetherian hypothesis.
  \item \emph{Irreducible fibers.} For faithfully flat $S$, weak content means
  every fiber is integral, since $S/\fp S$ embeds in $S\otimes\kappa(\fp)$.
  Given power-content, $V(c(J))$ is the set of primes $\fp$ with
  $\varphi^{-1}(V(\fp))\subseteq V(J)$. So the extra condition
  $c(I)\cap c(J)\subseteq\sqrt{c(I\cap J)}$ of \cite[Prop.~4.6]{nmeSh-OR3} says that each
  $\varphi^{-1}(V(\fp))$ is irreducible, which by flatness means the fiber over
  $\fp$ is irreducible. That proposition thus reads: integral fibers $=$ reduced
  fibers $+$ irreducible fibers.
  \item \emph{Examples.} In \cite[Ex.~4.4]{nmeSh-OR3}, $R[x]/(x^2)$ has non-reduced
  fibers. In \cite[Ex.~4.5]{nmeSh-OR3}, $R[x,y]/(xy)$ has reduced but reducible fibers.
\end{itemize}
\end{remark}

The bullet on irreducible fibers above reads \cite[Prop.~4.6]{nmeSh-OR3} as
``integral fibers $=$ reduced fibers $+$ irreducible fibers''. Pseudo-content
gives a second decomposition of the same kind.

\begin{proposition}\label{prop:wcpp}
A faithfully flat Ohm--Rush algebra $R\to S$ is weak content if and only if it
is power-content and pseudo-content. Neither of the last two conditions implies
the other.
\end{proposition}

\begin{proof}
If $S$ is weak content, it is pseudo-content by
Proposition~\ref{prop:wcpseudo} and power-content by
\cite[Prop.~4.6]{nmeSh-OR3}.

Conversely, suppose $S$ is power-content and pseudo-content, and let $\fp$ be a
prime of $R$. By Proposition~\ref{prop:pseudo}, every zero-divisor of
$S\otimes_R\kappa(\fp)$ is nilpotent, and by Remark~\ref{rem:power} this ring
is reduced. It is nonzero because $S$ is faithfully flat, so it is a domain.
By flatness $S/\fp S$ embeds in $S\otimes_R\kappa(\fp)$, so $\fp S$ is prime,
as in the bullet on irreducible fibers in Remark~\ref{rem:power}. Rush's criterion now shows that
$S$ is weak content.

For the last sentence: $k\to k[\varepsilon]/(\varepsilon^2)$ is pseudo-content
(Proposition~\ref{prop:wcpseudo}) but its fiber is not reduced, so it is not
power-content. Neither is $F_*R$ over a regular ring $R$ of positive
dimension when $F_*R$ is Ohm--Rush: it is faithfully flat and pseudo-content
but not weak content (Proposition~\ref{prop:frob}), so by the first part it is
not power-content. In the other
direction, the algebra $R[x,y]/(xy)$ of \cite[Ex.~4.5]{nmeSh-OR3} is
power-content, but $x$ is a zero-divisor that is not nilpotent in each fiber
$\kappa(\fp)[x,y]/(xy)$, so it is not pseudo-content.
\end{proof}

\section{Content as a fiber condition on blowups}\label{sec:fiber}

For a faithfully flat Ohm--Rush algebra, over any base, every condition in the
hierarchy is a condition on fibers. Weak content asks for integral fibers
over the points of $\operatorname{Spec}R$ (Section~\ref{sec:pointwise}). Content
asks for integral fibers over the points of every blowup of
$\operatorname{Spec}R$ (Theorem~\ref{thm:fiber}).

The section first shows that being a content algebra is a local property
(Proposition~\ref{prop:lg}). It then proves the fiber criterion,
Theorem~\ref{thm:fiber}, and derives two consequences: Dedekind--Mertens can
fail only where the residue field grows (Corollary~\ref{cor:grow}), and content
algebras are transitive (Corollary~\ref{cor:trans}).

\subsection*{Local--global principle}

Being a content algebra is a local property, over any base ring. This answers
the question raised after \cite[Prop.~3.3]{nmeSh-OR2}, and removes the semilocal
hypothesis from \cite[Prop.~3.4]{nmeSh-OR2}.

\begin{proposition}\label{prop:lg}
Let $R\to S$ be faithfully flat and Ohm--Rush. The following are equivalent:
\begin{enumerate}[label=\textup{(\arabic*)}]
  \item $S$ is a content $R$-algebra.
  \item $S_W=S\otimes_RR_W$ is a content $R_W$-algebra for every multiplicatively
  closed $W\subseteq R$.
  \item $S_{\fm}$ is a content $R_{\fm}$-algebra for every maximal ideal $\fm$
  of $R$.
\end{enumerate}
\end{proposition}

The proof uses the two standard facts recalled in Section~\ref{sec:defs}.

\begin{proof}
(1)$\Rightarrow$(2) is \cite[Thm.~6.2]{OhmRu-content} (see also
\cite[Prop.~2.3(4)]{nmeSh-OR2}), applied to the image of $W$ in $S$: each
$w\in W$ has $c(w)=wR$, which contains $w$.

(2)$\Rightarrow$(3). Take $W=R\setminus\fm$.

(3)$\Rightarrow$(1). Faithful flatness and the Ohm--Rush property are assumed,
so only Dedekind--Mertens needs proof. Fix $f,g\in S$ and put $I=c(f)$,
$J=c(g)$, $K=c(fg)$. These ideals are finitely generated, and $K\subseteq IJ$
because $fg\in c(f)c(g)S$. For $n\geq1$ set
\[
  G_n=I^{n}J\big/I^{n-1}K,\qquad \fa_n=\Ann_R(G_n).
\]
Each $G_n$ is a finitely generated $R$-module, and Dedekind--Mertens with
exponent $n$ says exactly that $G_n=0$.
\begin{itemize}
  \item \emph{The chain $\fa_1\subseteq\fa_2\subseteq\cdots$ increases.} The map
  $I\otimes_RG_n\to G_{n+1}$, $x\otimes(y+I^{n-1}K)\mapsto xy+I^nK$, is well
  defined and onto, because $I\cdot I^{n-1}K=I^nK$ and $I\cdot I^nJ=I^{n+1}J$.
  So anything that kills $G_n$ kills $G_{n+1}$.
  \item \emph{No maximal ideal contains $\bigcup_n\fa_n$.} Given $\fm$, apply (3)
  to $f/1$ and $g/1$ in $S_{\fm}$. Since contents localize, their contents are
  $I_{\fm}$, $J_{\fm}$ and $K_{\fm}$, so some $n$ gives
  $(I^nJ)_{\fm}=(I^{n-1}K)_{\fm}$, that is, $(G_n)_{\fm}=0$. As $G_n$ is
  finitely generated, some $s\notin\fm$ kills it, so $\fa_n\not\subseteq\fm$.
\end{itemize}
Hence $\bigcup_n\fa_n=R$. Since the chain increases, $1\in\fa_N$ for some $N$.
Then $G_N=0$, that is, $c(f)^Nc(g)=c(f)^{N-1}c(fg)$.
\end{proof}

\begin{remark}\label{rem:lg}
Let $U_n=\operatorname{Spec}R\setminus\Supp G_n$ be the set of primes where
exponent $n$ works. Each $U_n$ is open, and $U_1\subseteq U_2\subseteq\cdots$.
Condition (3) says the $U_n$ cover every maximal ideal, hence all of
$\operatorname{Spec}R$, and quasi-compactness gives $U_N=\operatorname{Spec}R$.
So the least local exponent is upper semicontinuous on $\operatorname{Spec}R$.
Local exponents therefore cannot grow without bound along a sequence of maximal
ideals $\fm_1,\fm_2,\dots$: the closed sets $\Supp G_n$ would all be nonempty,
and $V(\bigcup_n\fa_n)$ would contain a maximal ideal at which no exponent
works. No Noetherian hypothesis is needed.
\end{remark}

The hypothesis that $S$ is Ohm--Rush cannot be dropped, even for excellent
rings: in Example~\ref{ex:twist}, $\mathbb{Z}[t]\to B[t]$ becomes a polynomial
ring in one variable, hence content, after localizing at any maximal ideal,
but it is not Ohm--Rush. For a non-Noetherian example over $\mathbb{Z}$, see
\cite[Example~3.8]{nmeSh-OR3}.

\subsection*{The fiber criterion}

Theorem~\ref{thm:dm} shows that Dedekind--Mertens holds for $(f,g)$ when the
fibers over the blowup along $c(f)$ are domains, Proposition~\ref{prop:conv}
shows that a fiber that is not a domain gives a pair $(f,g)$ with $c(f)c(g)$ not
integral over $c(fg)$, and Theorem~\ref{thm:fiber} puts them together. So Dedekind--Mertens can fail only at a blowup point whose fiber is
not a domain, and for a weak content algebra this forces the residue field to
grow (Corollary~\ref{cor:grow}).

\begin{theorem}\label{thm:dm}
Let $R\to S$ be flat and Ohm--Rush, and let $f\in S$ with $I=c(f)\neq0$. If
$S\otimes_R\kappa(x)$ is a domain for every point $x$ of
$X=\operatorname{Bl}_I\operatorname{Spec}R$, then
for every $g\in S$ there is an $N$ such that $c(f)^{n+1}c(g)=c(f)^nc(fg)$
for all $n\geq N$.
\end{theorem}

\begin{proof}
Let $J=c(g)$ and $K=c(fg)\subseteq IJ$. Write $f=\sum a_if_i$ and
$g=\sum b_jg_j$, where $a_1,\dots,a_m$ generate $I$ and $b_1,\dots,b_p$
generate $J$. It suffices to show $KA=IJA$ for
$A=\mathcal O_{X,x}$ and every $x\in X$. Indeed, then $K\mathcal O_X=IJ\mathcal
O_X$, so the graded $R[It]$-module $M=\bigoplus_{n\geq0}I^{n+1}J/I^nK$ has
associated sheaf $\widetilde M=IJ\mathcal O_X/K\mathcal O_X=0$ on
$X=\operatorname{Proj}R[It]$. As a module over the standard graded Rees algebra $R[It]$, which
is generated in degree $1$ by $a_1t,\dots,a_mt$, $M$ is generated in degree $0$
by the finitely generated module $IJ/K$. Since $\widetilde M=0$, each of these
finitely many generators is killed by a power of every $a_it$, so $M_n=0$ for
$n\gg0$, which is Dedekind--Mertens.

Fix $x$ and choose a generator $a$ among the $a_i$ with $x$ in its chart. Then
$IA=aA$ with $a$ a nonzerodivisor on $A$; write $a_i=a\alpha_i$ with
$\alpha_i\in A$. Let $V=JA/\fm_AJA$, a finite-dimensional $\kappa(x)$-vector
space. For $r\in K\subseteq IJ$ we have $r/a\in JA$, and by Nakayama it
suffices that the classes $[r/a]$ span $V$.

Suppose they do not, and pick a nonzero $\kappa(x)$-linear map
$\lambda\colon V\to\kappa(x)$ vanishing on them. Consider three $R$-linear maps
into $\kappa(x)$:
\begin{itemize}
  \item $\varphi\colon IJ\to\kappa(x)$, $\varphi(r)=\lambda([r/a])$, which
  vanishes on $K$;
  \item $\chi\colon I\to\kappa(x)$, $\chi(r)=$ the residue of $r/a$, so
  $\chi(a_i)=\bar\alpha_i$ and $\chi(a)=1$;
  \item $\psi\colon J\to\kappa(x)$, $\psi(r)=\lambda([r])$, so
  $\psi(b_j)=\lambda_j:=\lambda([b_j])$, and the $\lambda_j$ are not all zero.
\end{itemize}
These maps satisfy
\[
  \varphi(rs)=\chi(r)\,\psi(s)\qquad(r\in I,\ s\in J),
\]
because $rs/a=(r/a)\cdot s$ with $r/a\in A$, and $\lambda$ is
$\kappa(x)$-linear.
Tensor with $S$, identifying $S\otimes IJ$ with $IJS$ by flatness. Since
$fg\in KS$, its image under $S\otimes\varphi$ is $0$. But
$fg=\sum a_ib_jf_ig_j$ and $\varphi(a_ib_j)=\chi(a_i)\psi(b_j)=\bar\alpha_i\lambda_j$, so in the
ring $S\otimes_R\kappa(x)$
\[
  0=\sum_{i,j}f_ig_j\otimes\bar\alpha_i\lambda_j
   =\Bigl(\sum_if_i\otimes\bar\alpha_i\Bigr)\Bigl(\sum_jg_j\otimes\lambda_j\Bigr)
   =(S\otimes\chi)(f)\cdot(S\otimes\psi)(g).
\]
Since $S\otimes\kappa(x)$ is a domain, one factor vanishes. If
$(S\otimes\chi)(f)=0$, put $U=\ker\chi$. Then $I/U$ embeds in $\kappa(x)$, so
by flatness the image of $f$ in $IS/US=S\otimes(I/U)$ is $0$. Thus $f\in US$
and $c(f)\subseteq U\subsetneq I$, a contradiction. If $(S\otimes\psi)(g)=0$,
the same argument gives $c(g)\subseteq\ker\psi\subsetneq J$.
\end{proof}

\begin{proposition}\label{prop:conv}
Let $R\to S$ be faithfully flat and Ohm--Rush, let $I$ be a finitely generated ideal of $R$, and let $x$
be a point of $X=\operatorname{Bl}_I\operatorname{Spec}R$. If
$S\otimes_R\kappa(x)$ is not a domain, then there
are $f,g\in S$ such that $c(f)c(g)$ is not contained in the integral closure of
$c(fg)$.
\end{proposition}

\begin{proof}
Let $x$ lie in the chart of $a\in I$, so $A=\mathcal O_{X,x}$ is a localization
of $R[I/a]$. For $k\geq0$ let $\rho_k\colon I^k\to\kappa(x)$ send $r$ to the
residue of $r/a^k$. These maps are $R$-linear, and
$\rho_k(r)\rho_l(r')=\rho_{k+l}(rr')$.

The fiber $S\otimes_R\kappa(x)$ is nonzero: it is
$(S\otimes_R\kappa(\fp))\otimes_{\kappa(\fp)}\kappa(x)$ for the image $\fp$ of
$x$ in $\operatorname{Spec}R$, and $S\otimes_R\kappa(\fp)\neq0$ by faithful
flatness. As it is not a domain, it has nonzero elements $\bar F,\bar G$ with
$\bar F\bar G=0$.
Every element of $\kappa(x)$ is a quotient of residues of elements of $R[I/a]$,
and each element of $R[I/a]$ has the form $r/a^k$ with $r\in I^k$. So after
multiplying $\bar F$ and $\bar G$ by nonzero elements of $\kappa(x)$, we may
write $\bar F=\sum s_i\otimes\rho_n(r_i)$ and $\bar G=\sum t_j\otimes
\rho_m(r'_j)$, with $r_i\in I^n$, $r'_j\in I^m$ and $s_i,t_j\in S$. Put
$f=\sum r_is_i$ and $g=\sum r'_jt_j$.
\begin{itemize}
  \item \emph{The images in the fiber.} Identify $S\otimes I^k$ with $I^kS$ by
  flatness. Then $(S\otimes\rho_n)(f)=\bar F$, $(S\otimes\rho_m)(g)=\bar G$,
  and $(S\otimes\rho_{n+m})(fg)=\sum s_it_j\otimes\rho_n(r_i)\rho_m(r'_j)
  =\bar F\bar G=0$.
  \item \emph{From fibers to contents.} Let $\rho\colon M\to\kappa(x)$ be
  $R$-linear on an ideal $M$, and $h\in MS$. Then $(S\otimes\rho)(h)=0$ if and
  only if $h\in(\ker\rho)S$, because $M/\ker\rho$ embeds in $\kappa(x)$, so by
  flatness $MS/(\ker\rho)S=S\otimes(M/\ker\rho)$ embeds in
  $S\otimes\kappa(x)$. This is the step used in Theorem~\ref{thm:dm}.
  \item \emph{$c(fg)$ is small.} Hence $fg\in(\ker\rho_{n+m})S$, so
  $c(fg)\subseteq\ker\rho_{n+m}$: every $u\in c(fg)$ lies in $I^{n+m}$ with
  $u/a^{n+m}\in\fm_A$.
  \item \emph{$c(f)$ and $c(g)$ are not.} Since $f\in I^nS$,
  $c(f)\subseteq I^n$. Since $\bar F\neq0$, $f\notin(\ker\rho_n)S$. As
  $f\in c(f)S$, this gives $c(f)\not\subseteq\ker\rho_n$, so some
  $r\in c(f)$ has $r/a^n$ a unit of $A$. Likewise some $r'\in c(g)$ has
  $r'/a^m$ a unit of $A$.
  \item \emph{Not integral.} $IA=aA$ is invertible, so $a$ is a
  nonzerodivisor on $A$. Put $w=rr'/a^{n+m}$, a unit of $A$. Suppose $z=rr'$
  satisfied $z^k+b_1z^{k-1}+\dots+b_k=0$ with $b_i\in c(fg)^i$. Every
  $u\in c(fg)$ has $u/a^{n+m}\in\fm_A$, so $b_i/a^{(n+m)i}\in\fm_A$. Dividing
  the equation by $a^{(n+m)k}$ gives $w^k\in\fm_A$, a contradiction. So
  $rr'\in c(f)c(g)$ is not integral over $c(fg)$.\qedhere
\end{itemize}
\end{proof}

The proof builds $f$ and $g$ inside $S$ from elements of $R$, so it never
base-changes $S$ and needs no Mittag-Leffler hypothesis. The Ohm--Rush
hypothesis is needed: $\mathbb{Z}\to\mathbb{Z}\times\mathbb{Q}\times\mathbb{Q}$
is faithfully flat and its generic fiber is not a domain. But if $c(f)$
denotes the intersection of the ideals $I$ with $f\in IS$, then
$c(n,a,b)=n\mathbb{Z}$, so $c(f)c(g)=c(fg)$ for all $f,g$.

\begin{theorem}\label{thm:fiber}
Let $R\to S$ be faithfully flat and Ohm--Rush, over any ring $R$. The
following are equivalent:
\begin{itemize}
  \item[(1)] $R\to S$ is content.
  \item[(2)] $c(f)c(g)$ is integral over $c(fg)$ for all $f,g\in S$.
  \item[(3)] $S\otimes_R\kappa(x)$ is a domain for every point $x$ of every
  blowup of $\operatorname{Spec}R$ along a finitely generated ideal.
  \item[(3$'$)] The same, for the blowups along the contents $c(f)\neq0$ of
  elements $f\in S$.
  \item[(4)] $S\otimes_R\kappa(V)$ is a domain for every ring map
  $\varphi\colon R\to V$ to a valuation ring $V$ such that $\varphi(R)$ and $V$
  have the same fraction field.
\end{itemize}
\end{theorem}

\begin{proof}
(1)$\Rightarrow$(2). Multiplying $c(f)^{n+1}c(g)=c(f)^nc(fg)$ by $c(g)^n$
gives
\[
  (c(f)c(g))^{n+1}=c(fg)\,(c(f)c(g))^n,
\]
so $c(fg)$ is a reduction of $c(f)c(g)$, and $c(f)c(g)$ is integral over
$c(fg)$.
(2)$\Rightarrow$(3) is Proposition~\ref{prop:conv}, (3)$\Rightarrow$(3$'$) is
clear, and (3$'$)$\Rightarrow$(1) is Theorem~\ref{thm:dm}.

(4)$\Rightarrow$(3). Let $x$ be a point of the blowup $X$ of
$\operatorname{Spec}R$ along a finitely generated ideal $I$, in the chart of
$a\in I$, and let $Q$ be a minimal prime of $A=\mathcal{O}_{X,x}$. Since $a$
is a nonzerodivisor on $A$, it lies outside $Q$, so the fraction field of $A/Q$
is generated by the image of $R$. A valuation ring $V$ of that field dominating
$A/Q$ has $\kappa(x)\subseteq\kappa(V)$, so
$S\otimes\kappa(x)\subseteq S\otimes\kappa(V)$ is a domain.

(3)$\Rightarrow$(4). Fix $\varphi\colon R\to V$. Each $z\in V$ is
$\varphi(b)/\varphi(c)$ with $b,c\in R$ and $\varphi(c)\neq0$. Then
$(b,c)V=\varphi(c)V$ is invertible, so $\operatorname{Spec}V\to\operatorname{Spec}R$
factors through the blowup along $(b,c)$, landing in the chart
$\operatorname{Spec}R[b/c]$, and the local ring of the image $x$ of the closed
point maps to $V$, with $b/c\mapsto z$. The blowup along a product of ideals
dominates the blowups along the factors. So $\kappa(V)$ is the directed union of
the images of the fields $\kappa(x)$, for the centers $x$ of $V$ on blowups
along finitely generated ideals. Since tensor products commute with directed colimits,
$S\otimes_R\kappa(V)$ is the directed union of the domains
$S\otimes_R\kappa(x)$ (the maps are injective, being base changes along field
extensions), hence a domain.
\end{proof}

Since contents are finitely generated, condition (2) says that $c(fg)$ is a
reduction of $c(f)c(g)$. When $R$ is a domain, it says that
$v(c(fg))=v(c(f))+v(c(g))$ for every valuation $v$ of $\operatorname{Frac}R$ that
is nonnegative on $R$.

\begin{corollary}[Residue fields must grow]\label{cor:grow}
Let $R\to S$ be a faithfully flat weak content algebra. If Dedekind--Mertens
fails for $(f,g)$, then some point $x$ of the blowup along $c(f)$, lying over a
prime $\fp$, has $\kappa(x)\neq\kappa(\fp)$ and $S\otimes_R\kappa(x)$ not a
domain. In particular $S\otimes_R\kappa(\fp)$ is not geometrically integral.
\end{corollary}

\begin{proof}
Theorem~\ref{thm:dm} gives a point $x$ whose fiber is not a domain. Weak content makes
$S\otimes_R\kappa(\fp)$ a domain, so $\kappa(x)\neq\kappa(\fp)$.
\end{proof}

Thus a faithfully flat weak content algebra, whose fibers over the points of
$\operatorname{Spec}R$ are already integral, is content exactly when the fibers
over the points of every blowup are integral too.

\begin{center}
\small
\begin{tabular}{>{\raggedright\arraybackslash}p{3.2cm}>{\raggedright\arraybackslash}p{2.6cm}>{\raggedright\arraybackslash}p{3.5cm}>{\raggedright\arraybackslash}p{4.0cm}}
\hline
Condition & Fibers must be & Over & Hypotheses\\
\hline
power-content & reduced & points of $\operatorname{Spec}R$ & flat, Ohm--Rush\\
pseudo-content & zero-divisors nilpotent & points of $\operatorname{Spec}R$ & flat, Ohm--Rush\\
weak content $=$ semicontent & integral & points of $\operatorname{Spec}R$ & faithfully flat\\
content & integral & points of every blowup of $\operatorname{Spec}R$ & faithfully flat, Ohm--Rush\\
stably content & geometrically integral & points of $\operatorname{Spec}R$ & faithfully flat, Mittag-Leffler\\
stably pseudo-content & zero, or geometrically irreducible with zero-divisors nilpotent & points of $\operatorname{Spec}R$ & flat, Mittag-Leffler\\
\hline
\end{tabular}
\end{center}

The first row is Remark~\ref{rem:power}, the second is
Proposition~\ref{prop:pseudo}, the third is Rush's criterion with
Theorem~\ref{thm:ws}, the fourth is Theorem~\ref{thm:fiber}, and the last two
are Corollary~\ref{cor:C} and Proposition~\ref{prop:stablepseudo}. The first three rows are related by
Proposition~\ref{prop:wcpp}: a ring is a domain exactly when it is nonzero,
reduced, and has only nilpotent zero-divisors.

\begin{remark}[Pure loci]\label{rem:pure}
Let $R\to S$ be faithfully flat and Ohm--Rush, and let $f\in S$. By
\cite[Lemma~3.6.4]{DET-MLiflat}, the map $R\to S$ sending $1$ to $f$ is pure
at exactly the primes of the open set
$U_f=\operatorname{Spec}R\setminus V(c(f))$, the \emph{pure locus} of $f$. (More
generally, a map $\varphi\colon N\to M$ to an Ohm--Rush module is cyclically
pure exactly when $N$ is Ohm--Rush and $c_M\circ\varphi=c_N$
\cite[Prop.~3.4.14(2)]{DET-MLiflat}, and cyclically pure maps into flat modules
are pure \cite[Lemma~3.3.1]{DET-MLiflat}. This goes back to
\cite[Thm.~1.3]{OhmRu-content}; see also \cite[Prop.~3.6]{Pic-endoplats}.)
\begin{itemize}
  \item \emph{Semicontent lives on pure loci.} $S$ is semicontent exactly when,
  for all $f,g\in S$, $c(fg)_\fp=c(g)_\fp$ for every $\fp\in U_f$. Indeed, if
  $c(f)_W=R_W$, then every prime disjoint from $W$ lies in $U_f$; conversely,
  take $W=R\setminus\fp$.
  \item \emph{Content extends across the exceptional divisor.} Let
  $X=\operatorname{Bl}_{c(f)}\operatorname{Spec}R$, which maps isomorphically
  onto $\operatorname{Spec}R$ over $U_f$. Since $c(f)\mathcal O_X$ is
  invertible, Dedekind--Mertens for $(f,g)$ says exactly that
  $c(fg)\mathcal O_X=c(f)c(g)\mathcal O_X$ (see the proof of
  Theorem~\ref{thm:dm}). Over $U_f$, where $c(f)\mathcal O_X=\mathcal O_X$, this
  is the semicontent identity. So content asks that this identity extend across
  the exceptional divisor, which lies over the complement of $U_f$.
\end{itemize}
In particular, the point $x$ of Corollary~\ref{cor:grow} lies on the
exceptional divisor, since $\kappa(x)\neq\kappa(\fp)$.
\end{remark}

\begin{corollary}[Transitivity]\label{cor:trans}
If $R\to S$ and $S\to T$ are content algebras, then so is $R\to T$.
\end{corollary}

\begin{proof}
$R\to T$ is faithfully flat, and it is Ohm--Rush by \cite[Lemma~3.8]{nmeSh-OR}.
For an ideal $J$ of $S$, let $c_R(J)$ be the ideal generated by the $c_R(a)$,
$a\in J$. Then $c_R(f)=c_R(c_S(f))$ for $f\in T$, since
$f\in c_S(f)T\subseteq c_R(c_S(f))T$, and $f\in IT$ implies $c_S(f)\subseteq IS$.
By Theorem~\ref{thm:fiber} and the valuative criterion
\cite[Thm.~6.8.3]{HuSw-book}, it suffices to show that
$c_R(f)c_R(g)V\subseteq c_R(fg)V$ for all $f,g\in T$ and every valuation ring
$V$ between $R/P$ and $\kappa(P)$, for $P$ a minimal prime of $R$. Fix $V$, with
valuation $v$. For $a\in S$ put $w(a)=v(c_R(a)V)$, and for a finitely generated
ideal $J$ of $S$ put $w(J)=v(c_R(J)V)$, the least $w(a)$ with $a\in J$. Then $w$
is ultrametric, as $c_R(a+b)\subseteq c_R(a)+c_R(b)$, and multiplicative, as
$c_R(ab)V=c_R(a)c_R(b)V$ by (2) for $R\to S$ and the valuative criterion. So if
$h\in S$ is integral over $J$, say $h^m+j_1h^{m-1}+\dots+j_m=0$ with
$j_i\in J^i$, then $w(h)\geq w(J)$; otherwise $h^m$ would have strictly smaller
value than every other term. Now take $J=c_S(fg)$. As $J\subseteq c_S(f)c_S(g)$,
$w(J)\geq w(c_S(f))+w(c_S(g))$. By (2) for $S\to T$, every element of
$c_S(f)c_S(g)$ is integral over $J$, which gives the reverse inequality. So
$v(c_R(fg)V)=v(c_R(f)c_R(g)V)$, and $c_R(f)c_R(g)V=c_R(fg)V$.
\end{proof}

This answers \cite[Question~5.2]{nmeSh-OR}; part~I shows that weak content,
semicontent and Gaussian algebras are transitive. It also settles
\cite[Example~3.11]{nmeSh-OR}. For Noetherian $R$, $S=R(X)$ is content over $R$
\cite[6.3(a)]{OhmRu-content}, and $T=S[[Y]]$ is content over the Noetherian ring
$S$ \cite{nmeSh-DMpower}. So $T$ is content over $R$, where part~I could conclude
only that it is semicontent.

\section{Semicontent algebras that are not content}\label{sec:examples}

By Theorem~\ref{thm:ws} and \cite[Prop.~2.4]{nmeSh-OR2}, faithfully flat
Ohm--Rush algebras satisfy
\[
  \text{content}\;\Longrightarrow\;
  \text{weak content}\;\Longleftrightarrow\;\text{semicontent}.
\]
The two examples in this section show that the one-way implication is strict.
By Corollary~\ref{cor:grow}, Dedekind--Mertens can fail only at a point of a
blowup where the residue field grows. In Example~\ref{ex:onedim} it grows from
$k$ to $k(\alpha)$, for instance from $\mathbb{R}$ to $\mathbb{C}$. In the
algebras $L_n$ of Example~\ref{ex:Ln} it grows purely inseparably.

Rush \cite[\S1]{Ru-content} proposed $R[[X]]$, with $R=k[u,v]$, as such an
example, using $f=u+vX+vX^2+\cdots$ and $g=v+X$. But $c(g)=R$, and
$c(fg)=(uv,u+v^2,v+v^2)$ contains $u-v$, hence $v^2$, hence $u$ and $v$. So
$c(fg)=c(f)$, and this pair satisfies Dedekind--Mertens. In fact, we showed that
$R[[X]]$ is content over every Noetherian ring $R$ \cite{nmeSh-DMpower}.

\begin{example}[Over a one-dimensional local domain]\label{ex:onedim}
Let $k$ be any field that is not algebraically closed. Choose $\alpha\notin k$
algebraic over $k$, let $h\in k[t]$ be its minimal polynomial, of degree
$r\geq2$, and let $L=k(\alpha)$. Let $H(x,y)=x^rh(y/x)$ be the homogenization of
$h$, and put
\[
  R=k[x,y]_{(x,y)}/(H-x^{r+1}),\qquad S=R\otimes_kL,\qquad
  f=y-\alpha x,\qquad g=H/f\in L[x,y].
\]
Then $R$ is a one-dimensional Noetherian local domain, and $S$ is semicontent but
not content: Dedekind--Mertens fails for $(f,g)$ for every $n$.

For $r=2$, write $h=t^2+ct+d$. The other root of $h$ is $-c-\alpha$, so
\[
  R=k[x,y]_{(x,y)}/(y^2+cxy+dx^2-x^3),\qquad f=y-\alpha x,\qquad
  g=y+(c+\alpha)x,\qquad fg=x^3.
\]
With $k=\mathbb{R}$ and $h=t^2+1$ this is the acnode $y^2+x^2=x^3$, with
$S=R\otimes_{\mathbb{R}}\mathbb{C}$. Over $\mathbb{F}_2$ one can take
$h=t^2+t+1$, and over $\mathbb{F}_p$ for $p$ an odd prime, $h=t^2-c$ with $c$
a nonsquare mod $p$.
\end{example}

\begin{proof}
Since $h$ is irreducible, so is $H$. It is the lowest-degree form of
$H-x^{r+1}$, and the lowest-degree form of a product is the product of the
lowest-degree forms, so $H-x^{r+1}$ is irreducible in $k[x,y]_{(x,y)}$. Thus, $R$ is
a one-dimensional Noetherian local domain. Let $\fm=(x,y)$ be its maximal ideal.
In $\operatorname{Frac}R$ put $t=y/x$. Since $x^rh(t) = H=x^{r+1}$, we have $x=h(t)$, and
$y=tx = th(t)$. So $\operatorname{Frac}R=k(t)$ with $t$ transcendental over $k$, and
the $h$-adic valuation $v$ of $k(t)$ is nonnegative on $R$ with $v(x)=v(y)=1$.

\emph{Semicontent.} $S$ is free over $R$, hence faithfully flat and Ohm--Rush.
Its closed fiber is $L$, and its generic fiber $L\otimes_kk(t)$ is a localization
of $L[t]$. Both are domains, so $S$ is weak content, hence semicontent by
Theorem~\ref{thm:ws}.

\emph{Not content.} Write $h/(t-\alpha)=b_{r-1}t^{r-1}+\dots+b_1t+b_0$ with
$b_i\in L$. Each $b_i$ is a monic polynomial in $\alpha$ over $k$ of degree
$r-1-i$, so $b_0,\dots,b_{r-1}$ is a basis of $L$ over $k$, hence of $S$ as a free $R$-module.
Since $g=\sum_ib_i\,x^{r-1-i}y^i$, this gives $c(g)=\fm^{r-1}$. Also $c(f)=\fm$,
and $fg=H=x^{r+1}$ in $S$, so $c(fg)=x^{r+1}R$. Hence, for every $n$,
\[
  v\bigl(c(f)^{n+1}c(g)\bigr)=n+r<n+r+1=v\bigl(c(f)^nc(fg)\bigr),
\]
and Dedekind--Mertens fails.
\end{proof}

In terms of Theorem~\ref{thm:fiber}, the center of $v$ on the blowup of
$\operatorname{Spec}R$ along $\fm$ has residue field $L$, and $L\otimes_kL$ is not
a domain. The hypothesis on $k$ is needed: if $k$ is algebraically closed, then by
Theorem~\ref{thm:main}, $R\otimes_kA$ is content over $R$ for every $k$-algebra $R$
and every domain $A\supseteq k$.

Over a polynomial ring the same field $L$ fails even weak content. Take
$\fp=(h(z))\subset k[z]$. Then $\fp L[z]$ is not prime, since $h(z)$ is a
multiple of $z-\alpha$ of degree $r\geq2$. So $L[z]$ is not weak content over
$k[z]$; for instance, $\mathbb{C}[z]$ is not weak content over
$\mathbb{R}[z]$. Proposition~\ref{prop:sharp} generalizes this argument.

\begin{example}[Over a polynomial ring]
\label{ex:Ln}
Fix $n\geq1$. Let $k=\mathbb{F}_p(s_0,\dots,s_n)$,
$G=s_0a_0^p+s_1a_1^p+\dots+s_na_n^p-1$, $C=k[a_0,\dots,a_n]/(G)$,
$L_n=\operatorname{Frac}C$, and $F=k(s_0^{1/p},\dots,s_n^{1/p})$. For $n=1$,
$L_1$ is the field of \cite[Example~4.10]{nmeSh-OR2}.
\begin{enumerate}[label=\textup{(\arabic*)}]
  \item $k[x_1,\dots,x_n]\to L_n[x_1,\dots,x_n]$ is weak content, hence
  semicontent \cite[Cor.~4.3]{nmeSh-OR2}.
  \item For $n\geq2$ it is not content.
  \item $k[x_1,\dots,x_{n+1}]\to L_n[x_1,\dots,x_{n+1}]$ is not even weak
  content.
\end{enumerate}
For $n=1$ the map in (1) is content: $k$ is algebraically closed in $L_1$, so
\cite[Prop.~6.8]{nmeSh-OR2} applies. The first case of interest is therefore $n=2$, with
$k=\mathbb{F}_p(s,t,u)$ and $L_2=\operatorname{Frac}k[a,b,c]/(sa^p+tb^p+uc^p-1)$.
This algebra is content over $k[x]$, semicontent but not content over
$k[x,y]$, and not weak content over $k[x,y,z]$. Like the algebras of
Example~\ref{ex:onedim}, it is semicontent but not content, now
over a regular base and coming from a field extension with $k$ algebraically
closed in $L_2$.
\end{example}

\begin{proof}
The key fact is that for a field $K'\supseteq k$, $L_n\otimes_kK'$ is a domain
if and only if $K'\not\supseteq F$. Indeed, $L_n\otimes_kK'$ is a localization
of $K'[a_0,\dots,a_n]/(G)$ at nonzerodivisors, so it is a domain exactly when
$G$ is irreducible over $K'$. Over $K'^{1/p}$, $G=\ell^p$ with
$\ell=\sum s_i^{1/p}a_i-1$, so any factor of $G$ over $K'$ has the form
$\lambda\ell^j$. For $0<j<p$ the coefficient of $a_i$ in $\ell^j$ is
$\pm j\,s_i^{1/p}$, so such a factor exists exactly when every $s_i^{1/p}$ lies
in $K'$. Taking $K'=k$ shows that $C$ is a domain.

(1) By Rush's criterion \cite[Thm.~1.2]{Ru-content} it suffices that $L_n\otimes_kK'$
is a domain for $K'=\operatorname{Frac}(k[x]/P)$ and every prime $P$. If
$K'\supseteq F$, then $k=F^p\subseteq K'^p$, so
$K'=K'^p(\bar x_1,\dots,\bar x_n)$ and $[K':K'^p]\leq p^n$. But $K'$ is finitely
generated over $\mathbb{F}_p$ of transcendence degree at least $n+1$, so
$[K':K'^p]\geq p^{n+1}$, a contradiction.

(2) Put $X_i=x_i^p-s_i$ and
$h=X_1(x_1a_1+\dots+x_na_n-1)+X_2a_0$. In $C$ the monomials whose exponent of
$a_1$ is below $p$ form a $k$-basis, and
$1,a_0,\dots,a_n,a_0^p,a_2^p,\dots,a_n^p$ are among them. So $c(h)=(X_1,X_2)$.
Frobenius is additive and
$a_1^p=(1-s_0a_0^p-\sum_{i\geq2}s_ia_i^p)/s_1$, which gives
\[
  c(h^p)=\Bigl(X_1^{p+1},\;X_1^p(s_1X_i-s_iX_1)\ \ (2\leq i\leq n),\;
  X_2^p-s_0X_1^p-\tfrac{s_0}{s_1}X_1^{p+1}\Bigr).
\]
The ideal $\fm=(X_1,\dots,X_n)$ is maximal with residue field
$F'=k(s_1^{1/p},\dots,s_n^{1/p})$, and $X_1,\dots,X_n$ are regular parameters
of $R_\fm$. On the $X_1$-chart of the blowup of $\fm$, put $t_i=X_i/X_1$ for
$i\geq2$. The exceptional divisor there is $\operatorname{Spec}F'[t_2,\dots,t_n]$,
and $q=(t_2^p-s_0,t_3,\dots,t_n)$ is a closed point of it with residue field
$F$. The local ring $\mathcal O_q$ is regular with regular parameters
$X_1,\,t_2^p-s_0,\,t_3,\dots,t_n$, and $t_2$ is a unit in it. Let $v$ be the
$\fm_q$-adic order on $\mathcal O_q$, which is the valuation of the exceptional
divisor of the blowup of $q$; it gives each of these parameters value $1$. Now
$X_2=X_1t_2$, $X_i=X_1t_i$ for $i\geq3$, $s_1X_i-s_iX_1=X_1(s_1t_i-s_i)$ with
$s_1t_i-s_i$ a unit at $q$ for $i\geq2$, and
$X_2^p-s_0X_1^p=X_1^p(t_2^p-s_0)$. So $v(X_1)=v(X_2)=1$, $v(X_i)=2$ for
$i\geq3$, $v(s_1X_i-s_iX_1)=1$ for $i\geq2$, and $v(X_2^p-s_0X_1^p)=p+1$.
Hence $v(c(h))=1$ but $v(c(h^p))=p+1$, the value of $X_1^{p+1}$.

If Dedekind--Mertens held for every pair, then $v(c(fg))=v(c(f))+v(c(g))$ for
all $f,g$, and so $v(c(h^p))=p$. So Dedekind--Mertens fails for some pair
$(h,h^j)$ with $1\leq j<p$; for $p=2$ it already fails for $(h,h)$.

(3) The maximal ideal
$(x_1^p-s_1,\dots,x_n^p-s_n,\,x_{n+1}^p-s_0)$ has residue field $F$.
\end{proof}

As in Example~\ref{ex:onedim}, the residue fields of points of
$\operatorname{Spec}k[x_1,\dots,x_n]$ never contain $F$, but a point of a
blowup does, and there $L_n\otimes F$ is non-reduced. So $L_n$ is not
geometrically integral over $k$, and (2) also follows from
Theorem~\ref{thm:twovar}. In fact $k[x_1,\dots,x_m]\to L_n[x_1,\dots,x_m]$ is not
content for any $m\geq2$.

\begin{remark}[Integral dependence fails]\label{rem:intdep}
By Theorem~\ref{thm:fiber}, each algebra in Examples~\ref{ex:onedim}
and~\ref{ex:Ln} ($n\geq2$) has elements $f,g$ with $c(f)c(g)$ not integral over
$c(fg)$. In Example~\ref{ex:onedim}, $c(f)c(g)=\fm^r$ contains $x^r$, which is
not integral over $c(fg)=(x^{r+1})$, since $v(x)=1$. For $L_n$ with $p=2$, $X_1^2$ lies in $c(h)^2$ but not in the
integral closure of $c(h^2)$.
\end{remark}

\section{Base change}\label{sec:gi}

This section first shows that geometrically integral fibers make a faithfully
flat Ohm--Rush algebra content (Theorem~\ref{thm:gi}). Over a field this gives
Theorem~\ref{thm:main}: if $A$ is geometrically integral over $k$, then
$R\otimes_kA$ is content over every $k$-algebra $R$, and the hypothesis is sharp
(Proposition~\ref{prop:sharp}). The section then determines which conditions
hold after every base change. Stable content means faithfully flat and
Mittag-Leffler with geometrically integral fibers (Corollary~\ref{cor:C}). The
Mittag-Leffler property cannot be checked locally (Examples~\ref{ex:twist}
and~\ref{ex:twistp}) unless pure loci are open (Corollary~\ref{cor:openpure})
or the algebra is flat and finitely presented (Remark~\ref{rem:fpML}). The section ends with stable versions of weak content,
power-content, pseudo-content and the McCoy property
(Propositions~\ref{prop:stable} and~\ref{prop:stablepseudo},
Remark~\ref{rem:mccoy}).

\subsection*{Geometrically integral base change}

\begin{theorem}\label{thm:gi}
A faithfully flat Ohm--Rush algebra all of whose fibers $S\otimes_R\kappa(\fp)$
are geometrically integral is a content algebra.
\end{theorem}

\begin{proof}
A point $x$ of a blowup lies over some prime $\fp$, and
$S\otimes_R\kappa(x)=(S\otimes_R\kappa(\fp))\otimes_{\kappa(\fp)}\kappa(x)$ is a
domain. So $S$ is content by Theorem~\ref{thm:fiber}, (3)$\Rightarrow$(1).
\end{proof}

\begin{theorem}\label{thm:main}
Let $k$ be a field with algebraic closure $\kb$, and let $A$ be a commutative
$k$-algebra such that $A\otimes_k\kb$ is a domain \textup{(}$A$ is
\emph{geometrically integral} over $k$\textup{)}. Then for every commutative
$k$-algebra $R$, the ring $S=R\otimes_k A$ is a content $R$-algebra.
\end{theorem}

\begin{proof}
$S=R\otimes_kA$ is free and nonzero over $R$, so it is faithfully flat and
Ohm--Rush (Corollary~\ref{cor:ff}). Its fiber over a prime $\fp$ of $R$ is
$\kappa(\fp)\otimes_kA$, and
$(\kappa(\fp)\otimes_kA)\otimes_{\kappa(\fp)}K=K\otimes_kA$ is a domain for
every field $K\supseteq\kappa(\fp)$, because $A$ is geometrically integral over
$k$. So Theorem~\ref{thm:gi} applies.
\end{proof}

\begin{proposition}[The hypothesis is sharp, even for weak content]\label{prop:sharp}
Let $A\neq0$ be a $k$-algebra with $A\otimes_k\kb$ not a domain. Then there exists
$r\geq1$ and a maximal ideal $\fm$ of $k[x_1,\dots,x_r]$ such that, for every
$n\geq r$, $\fm\cdot A[x_1,\dots,x_n]$ is a proper ideal that is not prime.
Consequently $A[x_1,\dots,x_n]$ is not a weak content
$k[x_1,\dots,x_n]$-algebra for any $n\geq r$, so it is neither semicontent nor
content.

\end{proposition}

\begin{proof}
Take nonzero $u,v\in A\otimes_k\kb$ with $uv=0$. Their coefficients lie in a
finite extension $F=k(\alpha_1,\dots,\alpha_r)$ of $k$, and
$A\otimes_kF\subseteq A\otimes_k\kb$ by flatness, so $A\otimes_kF$ is not a
domain. Let $\fm$ be the kernel of $k[x_1,\dots,x_r]\to F$, $x_i\mapsto\alpha_i$.
It is maximal, with residue field $F$.

Fix $n\geq r$, and put $R=k[x_1,\dots,x_n]$ and
$S=R\otimes_kA=A[x_1,\dots,x_n]$. The ideal $\fm R$ is prime, since
$R/\fm R\cong F[x_{r+1},\dots,x_n]$, and
\[
  S/\fm S\;\cong\;(R/\fm R)\otimes_kA\;\cong\;(A\otimes_kF)[x_{r+1},\dots,x_n],
\]
which is nonzero and not a domain. So $(\fm R)S=\fm S$ is a proper ideal that
is not prime. As $S$ is Ohm--Rush over $R$ (Corollary~\ref{cor:ff}), Rush's
criterion \cite[Thm.~1.2]{Ru-content} shows that $S$ is not weak content over
$R$.
\end{proof}

\begin{corollary}\label{cor:sharp}
For a nonzero $k$-algebra $A$, the following are equivalent:
\begin{enumerate}[label=\textup{(\arabic*)}]
  \item $R\otimes_kA$ is a content $R$-algebra for every $k$-algebra $R$.
  \item $R\otimes_kA$ is a weak content $R$-algebra for every $k$-algebra $R$.
  \item $A[x_1,\dots,x_n]$ is a weak content $k[x_1,\dots,x_n]$-algebra for
  every $n$.
  \item $A$ is geometrically integral over $k$.
\end{enumerate}
\end{corollary}

\begin{proof}
(4)$\Rightarrow$(1) is Theorem~\ref{thm:main}. (1)$\Rightarrow$(2) holds because content
implies weak content \cite[Prop.~2.4]{nmeSh-OR2}. (2)$\Rightarrow$(3) is trivial, and
(3)$\Rightarrow$(4) is Proposition~\ref{prop:sharp}.
\end{proof}

The same holds with ``semicontent'' in place of ``weak
content'' in (2) and (3). Polynomial bases are needed in (3). Over $R=k$, since
every content ideal is $0$ or $k$, $A$ is content exactly when it is a domain.
For instance $\mathbb{C}$ is content over $\mathbb{R}$, yet fails (3) by
Example~\ref{ex:onedim}.

\begin{remark}[Consequences]\label{rem:cons}
\leavevmode
\begin{itemize}
  \item If $k$ is algebraically closed, every $k$-domain $A$ qualifies, since
  $A\otimes_k\kb=A$.
  \item For a field extension $L/k$, $L\otimes_k\kb$ is a domain exactly when
  $L/k$ is regular: separable, with $k$ algebraically closed in $L$. So
  $R\otimes_kL$ is a content $R$-algebra for every regular extension $L/k$. For
  example, $L[x_1,\dots,x_n]$ is content over $k[x_1,\dots,x_n]$. By
  Proposition~\ref{prop:sharp}, every non-regular extension fails over some
  polynomial base.
\end{itemize}
\end{remark}

\subsection*{Stable content}

Over any base ring $A$, three natural stability conditions on $A\to B$ are
equivalent, and they hold exactly when $B$ is faithfully flat and
Mittag-Leffler over $A$ with geometrically integral fibers. Over a field this
is Theorem~\ref{thm:main} together with Proposition~\ref{prop:sharp}.

For a ring map $A\to B$, consider:
\begin{enumerate}
  \item[\textup{($\alpha$)}] \emph{Stably content:} $R\to R\otimes_AB$ is content for every
  $A$-algebra $R$.
  \item[\textup{($\beta$)}] \emph{Polynomially stably content:}
  $A[x_1,\dots,x_n]\to B[x_1,\dots,x_n]$ is content for every $n\geq0$.
  \item[\textup{($\gamma$)}] \emph{Algebraically stably content:} $R\to R\otimes_AB$ is content for
  every $A$-algebra $R$ that is integral over $A$.
  \item[\textup{($\delta$)}] \emph{Geometrically integral fibers:} $A\to B$ is faithfully flat, and
  every fiber $B\otimes_A\kappa(\fp)$ is geometrically integral over
  $\kappa(\fp)$.
\end{enumerate}
Clearly ($\alpha$) implies ($\beta$) and ($\gamma$). Reading ``algebraic'' as ``integral'' makes
($\gamma$) as weak as possible; the results below hold for any reading that includes
finite extensions.

\begin{proposition}\label{prop:A}
Each of \textup{($\beta$)} and \textup{($\gamma$)} implies \textup{($\delta$)} and that $B$ is
Mittag-Leffler over $A$.
\end{proposition}

\begin{proof}
Content passes to quotients $S/IS$ over $R/I$ \cite[Prop.~3.6(3)]{nmeSh-OR2} and to
localizations at multiplicative subsets of the base \cite[Thm.~6.2]{OhmRu-content}.

\emph{($\delta$) from ($\beta$).} The case $n=0$ gives faithful flatness. Passing to the
quotient by $\fp A[x]$ and then localizing at $(A/\fp)\setminus\{0\}$ shows
that $\kappa(\fp)[x_1,\dots,x_n]\to(B\otimes_A\kappa(\fp))[x_1,\dots,x_n]$ is
content for every $n$. By Proposition~\ref{prop:sharp}, $B\otimes_A\kappa(\fp)$ is
geometrically integral.

\emph{($\delta$) from ($\gamma$).} Taking $R=A$ gives faithful flatness. Given $\fp$ and a
finite extension $F=\kappa(\fp)(\alpha_1,\dots,\alpha_r)$, scale the
$\alpha_i$ to be integral over $A/\fp$ and put
$R=(A/\fp)[\alpha_1,\dots,\alpha_r]$. It is integral over $A$ with fraction
field $F$, so localizing shows that $F\to B\otimes_AF$ is content, and
$B\otimes_AF$ is a domain. As $B\otimes_A\overline{\kappa(\fp)}$ can be
represented as the union of all such rings, it must also be a domain.

\emph{Mittag-Leffler from ($\beta$) or ($\gamma$).} As $B$ is flat, by
Proposition~\ref{prop:picavet} it suffices that the base changes of $B$ to the
trivial extensions $A\ltimes A^n$ be Ohm--Rush. Under ($\gamma$) they are content,
since $A\ltimes A^n$ is finite over $A$. Under ($\beta$), since
$A\ltimes A^n\cong A[x_1,\dots,x_n]/(x_1,\dots,x_n)^2$, the base change is the
quotient of $B[x_1,\dots,x_n]$ by the extension of $(x_1,\dots,x_n)^2$, which is
content over $A\ltimes A^n$ by the first sentence of this proof.
\end{proof}

\begin{theorem}\label{thm:B}
If $B$ is flat and Mittag-Leffler over $A$, and every fiber
$B\otimes_A\kappa(\fp)$ is geometrically integral over $\kappa(\fp)$, then
$A\to B$ is stably content.
\end{theorem}

\begin{proof}
The fibers are domains, hence nonzero, so $B$ is faithfully flat over $A$. Let
$R$ be an $A$-algebra and $S=R\otimes_AB$. Then $S$ is faithfully flat over
$R$ by base change, and Ohm--Rush by Proposition~\ref{prop:picavet}. Its fibers
$(B\otimes_A\kappa(\fp))\otimes_{\kappa(\fp)}\kappa(\mathfrak P)$ are domains,
so Theorem~\ref{thm:gi} applies.
\end{proof}

\begin{corollary}\label{cor:C}
For any ring map $A\to B$, conditions \textup{($\alpha$)}, \textup{($\beta$)} and
\textup{($\gamma$)} are equivalent. They hold exactly when \textup{($\delta$)} holds and $B$
is Mittag-Leffler over $A$.
\end{corollary}

\begin{proof}
($\alpha$) implies ($\beta$) and ($\gamma$). Each of those gives ($\delta$) and the Mittag-Leffler
property by Proposition~\ref{prop:A}, and then ($\alpha$) by Theorem~\ref{thm:B}.
\end{proof}

Over a field every module is free, so the conditions reduce to $B$ being
nonzero and geometrically integral. Projective algebras with geometrically
integral fibers, such as $A[x,y]/(y^2-h(x))$ for suitable $h$, are covered
without any Mittag-Leffler theory beyond Kaplansky's theorem \cite{Kap-projmod}.
So are Picavet's \emph{algebraically projective} algebras, the retracts of
polynomial algebras: they are projective \cite[Prop.~2.2]{Pic-aflat}, with
geometrically integral fibers, so they are stably content, which strengthens
\cite[Prop.~2.5(2)]{Pic-aflat}. More generally, his \emph{algebraically flat}
algebras, the direct limits of polynomial algebras in finitely many variables
\cite[Thm.~1.3]{Pic-aflat}, are faithfully flat \cite[Cor.~1.11]{Pic-aflat} with
geometrically integral fibers. By Theorem~\ref{thm:gi} and
Corollary~\ref{cor:C}, such an algebra is content whenever it is Ohm--Rush, and
stably content exactly when it is Mittag-Leffler.

\begin{example}[Locally free, but not Mittag-Leffler]\label{ex:twist}
For each prime number $p$ put $b_p=\lfloor\log_2p\rfloor$ and $y_p=(x-b_p)/p$,
and let $B=\mathbb{Z}[x,\,y_p : p\text{ prime}]\subseteq\mathbb{Q}[x]$. With every $b_p=0$ this is the ring of Eakin and Silver \cite{EakSi-almost},
which is neither Noetherian nor Ohm--Rush over $\mathbb{Z}$
\cite[Example~3.8]{nmeSh-OR3}. The shifts $b_p$ change that:
\begin{enumerate}[label=\textup{(\arabic*)}]
  \item $B\otimes\mathbb{Z}_{(p)}=\mathbb{Z}_{(p)}[y_p]$ is a polynomial ring
  for every $p$, and $B\otimes\mathbb{Q}=\mathbb{Q}[x]$. So
  $\mathbb{Z}\to B$ is faithfully flat with geometrically integral fibers, and
  after localizing at any prime of $\mathbb{Z}$ it is free, hence
  Mittag-Leffler and stably content.
  \item $B$ is an excellent regular UFD of dimension $2$.
  \item $\mathbb{Z}\to B$ is Gaussian.
  \item $\mathbb{Z}[t]\to B[t]$ is not Ohm--Rush. Hence $B$ is not
  Mittag-Leffler over $\mathbb{Z}$, and $\mathbb{Z}\to B$ is not stably content.
\end{enumerate}
\end{example}

\begin{proof}
\emph{The key fact.} For each nonzero $h\in\mathbb{Z}[x]$, $p$ divides
$h(b_p)$ for only finitely many $p$. Indeed, $|h(b_p)|<p$ for large $p$, since
$b_p\leq\log_2p$, so $p\mid h(b_p)$ forces $h(b_p)=0$. But $h$ has finitely
many roots, and $b_p$ takes each value for only finitely many $p$.

(1) As $x=b_p+py_p$, and $y_q=(x-b_q)/q$ with $q$ a unit of
$\mathbb{Z}_{(p)}$ for $q\neq p$, we get
$B\otimes\mathbb{Z}_{(p)}=\mathbb{Z}_{(p)}[y_p]$; also
$B\otimes\mathbb{Q}=\mathbb{Q}[x]$. So $B$ is torsion-free, hence flat, and
$B/pB\cong\mathbb{F}_p[y_p]$. The fibers $\mathbb{F}_p[y_p]$ and
$\mathbb{Q}[x]$ are nonzero and geometrically integral, and
$\mathbb{Z}_{(p)}\to\mathbb{Z}_{(p)}[y_p]$ is stably content by
Corollary~\ref{cor:C}.

(2) Let $e_p$ be the valuation of $\mathbb{Q}(x)=\mathbb{Q}(y_p)$ given by the
prime element $p$ of $\mathbb{Z}_{(p)}[y_p]$. Since $B$ is torsion-free over
$\mathbb{Z}$, it is the intersection, inside $B\otimes\mathbb{Q}=\mathbb{Q}[x]$,
of its localizations $B\otimes\mathbb{Z}_{(p)}=\mathbb{Z}_{(p)}[y_p]$: if $f$
lies in each of them, the ideal $\{n\in\mathbb{Z}:nf\in B\}$ is contained in no
$p\mathbb{Z}$, so $f\in B$. So $f\in\mathbb{Q}[x]$ lies in $B$ exactly
when $e_p(f)\geq0$ for every $p$. For $h\in\mathbb{Z}[x]$ we have $h\equiv
h(b_p)$ modulo $p\,\mathbb{Z}_{(p)}[y_p]$, because $x\equiv b_p$. So
$e_p(h)>0$ exactly when $p\mid h(b_p)$, and by the key fact every nonzero
$f\in\mathbb{Q}[x]$ has $e_p(f)=0$ for all but finitely many $p$.

By Cohen's theorem \cite[Tag~05KG]{stacks-project}, $B$ is Noetherian if every
prime $P$ of $B$ is finitely generated. If $p\in P$, then $P=pB+gB$ for some
$g$, since $B/pB\cong\mathbb{F}_p[y_p]$ is a principal ideal domain. If $P\neq0$
and $P\cap\mathbb{Z}=0$, then $P=h\mathbb{Q}[x]\cap B$ for an irreducible
$h\in\mathbb{Z}[x]$. Put $h^*=h\prod_pp^{-e_p(h)}$, a finite product. Then
$e_p(h^*)=0$ for all $p$, so $h^*\in P$. If $f=h^*k\in P$ with
$k\in\mathbb{Q}[x]$, then $e_p(k)=e_p(f)\geq0$ for all $p$, so $k\in B$. Thus
$P=h^*B$. So $B$ is Noetherian, and it is a UFD because its height-one primes
$pB$ and $h^*B$ are principal. Its local rings are local rings of
$\mathbb{Z}_{(p)}[y_p]$ or of $\mathbb{Q}[x]$, so $B$ is regular of dimension
$2$.

For excellence: $B$ is regular, hence universally catenary, and its local
rings are local rings of the excellent rings $\mathbb{Z}[T]$ and
$\mathbb{Q}[x]$, so $B$ is a G-ring. For J-2 we use
\cite[Tag~07PC]{stacks-project}: for each prime $P$ and each finite purely
inseparable extension $L/\kappa(P)$, we need a finite $B$-algebra that is a
domain with fraction field $L$ whose regular locus contains a nonempty open
set. For $P=0$ take $B$. For $P=h^*B$ as above, $L=\kappa(P)$ has
characteristic $0$; take $B/P$. If $e_p(h)=0$, then modulo $p$, $h^*$ is a unit
times the nonzero constant $h(b_p)$, so no prime of $B$ contains both $p$ and
$h^*$; hence $\operatorname{Spec}(B/P)$ is finite, and its generic point is an
open regular point. For $P=pB$, $L=\mathbb{F}_p(y_p^{1/q})$ for a power $q$ of
$p$; take $\mathbb{F}_p[y_p^{1/q}]$. For $P$ maximal containing $p$,
$\kappa(P)$ is finite, hence perfect; take $B/P$.

(3) For $0\neq f\in B$ and $N\geq1$, $f\in NB$ exactly when
$e_p(f)\geq v_p(N)$ for every $p$. So $c(f)=\bigl(\prod_pp^{e_p(f)}\bigr)$ and
$f\in c(f)B$, and $c(fg)=c(f)c(g)$ because each $e_p$ is a valuation. With
(1), $\mathbb{Z}\to B$ is Gaussian.

(4) For every $p$, $x+t=py_p+(t+b_p)$ lies in $(p,\,t+b_p)B[t]$. A polynomial
$g$ in every ideal $(p,\,t+b_p)$ of $\mathbb{Z}[t]$ has $p\mid g(-b_p)$ for
every $p$, so $g=0$ by the key fact applied to $g(-x)$. If $B[t]$ were
Ohm--Rush over $\mathbb{Z}[t]$, then $c(x+t)$ would lie in every
$(p,\,t+b_p)$, hence be $0$, which is absurd since $x+t\neq0$. By
Proposition~\ref{prop:picavet}, $B$ is not Mittag-Leffler, and by
Corollary~\ref{cor:C}, $\mathbb{Z}\to B$ is not stably content.
\end{proof}

So the Mittag-Leffler property, and with it stable content, cannot be checked
locally on $A$, even for excellent regular rings. In terms of
\cite[Thm.~3.7.1]{DET-MLiflat}, the failure is visible in $\mathbb{Z}^2$: the
injective map $(m,n)\mapsto m+nx$ from $\mathbb{Z}^2$ to $B$ is pure only at
the generic point, since modulo $p$ it kills $(-b_p,1)$, while every map
$\mathbb{Z}\to B$ has open pure locus \cite[Lemma~3.6.4]{DET-MLiflat}. So the
rank-one test that decides the Ohm--Rush property over a Pr\"ufer domain
\cite[Prop.~3.7.2]{DET-MLiflat} does not decide the Mittag-Leffler property.
Nor can the Ohm--Rush property be checked locally: $\mathbb{Z}[t]\to B[t]$ is a faithfully
flat map of excellent rings that becomes a polynomial ring in one variable
after localizing at any maximal ideal, yet it is not
Ohm--Rush. Its fiber over each prime $P$ of $\mathbb{Z}[t]$ is a polynomial ring
$\kappa(P)[u]$, and $B[t]/PB[t]$ embeds in that fiber by flatness, so prime
ideals of $\mathbb{Z}[t]$ extend to prime ideals, and primary ideals to primary
ideals \cite[Thm.~23.2]{Mats}. So the fiber conditions in Rush's criterion and
in Proposition~\ref{prop:pseudo} do not by themselves give the Ohm--Rush
property. This contrasts with \cite[Thms.~3.4 and~3.6]{nmeSh-OR3}: over a
Dedekind domain, and over a one-dimensional domain when $S$ is a Noetherian
domain, the Ohm--Rush property of a Noetherian faithfully flat algebra can be
checked at the maximal ideals.

In fact, $B$ is a directed union of polynomial rings in one variable over
$\mathbb{Z}$. For a finite set $S$ of primes, put $N=\prod_{p\in S}p$, choose
$c\in\mathbb{Z}$ with $c\equiv b_p\pmod p$ for $p\in S$, and let $z_S=(x-c)/N$.
Then $y_p=(N/p)z_S+(c-b_p)/p$ for $p\in S$; and writing $1=\sum_{p\in S}e_pN/p$
gives $z_S=\sum_{p\in S}e_p\bigl(y_p+(b_p-c)/p\bigr)$. So
$\mathbb{Z}[x,y_p:p\in S]=\mathbb{Z}[z_S]$. Thus $B$ is algebraically flat over
$\mathbb{Z}$ in the sense of Picavet, as is the ring of Eakin and Silver
\cite[Rem.~1.20(3)]{Pic-aflat}, and a directed union of polynomial rings in one
variable need not be Mittag-Leffler, even when it is an excellent regular
Noetherian UFD. The same argument applies to Example~\ref{ex:twistp} below,
over the principal ideal domain $k[s]$.

\begin{example}[Positive characteristic]\label{ex:twistp}
The construction also works in characteristic $p>0$, if the shifts are chosen
with care. Let $k=\mathbb{F}_p(u_1,u_2,\dots)$ and $A=k[s]$. There are
countably many monic irreducible $\pi\in A$, so we may choose distinct indices
$n(\pi)$ such that $u_{n(\pi)}$ does not occur in the coefficients of $\pi$.
Put $b_\pi=u_{n(\pi)}$ and $y_\pi=(x-b_\pi)/\pi$, and let
$B=A[x,\,y_\pi:\pi]\subseteq k(s)[x]$. Then (1)--(4) of
Example~\ref{ex:twist} hold with $\mathbb{Z}$ replaced by $A$. So $A$ and $B$
are excellent regular Noetherian rings of characteristic $p$, and $B$ is locally
free, but not Mittag-Leffler, over $A$.
\end{example}

\begin{proof}
Two points of the proof of Example~\ref{ex:twist} change.

\emph{The key fact.} For each nonzero $h\in A[x]$, $\pi$ divides $h(b_\pi)$
for only finitely many $\pi$. Indeed, $h$ has coefficients in
$\mathbb{F}_p(u_1,\dots,u_N)[s]$ for some $N$, and only finitely many $\pi$
have $n(\pi)\leq N$. If $n=n(\pi)>N$, then $h$ and $\pi$ have coefficients in
$E_0=\mathbb{F}_p(u_j:j\neq n)$, and $u_n$ is transcendental over
$E_0(\alpha)$ for a root $\alpha$ of $\pi$. So $\pi\mid h(b_\pi)$ forces
$h(\alpha,x)=0$, that is, $\pi$ divides every $x$-coefficient of $h$. With the
key fact, the rest of the proof goes through verbatim, except for J-2.

\emph{J-2.} For $P\neq0$ the argument is as before, except that for $P=h^*B$
one takes any finite $B/P$-algebra that is a domain with fraction field $L$.
For $P=0$, write $L=\kappa(P)(\theta_1,\dots,\theta_r)$ with every
$\theta_i^q\in E[s,x]$, where $E=\mathbb{F}_p(u_1,\dots,u_N)$ for some $N$. Let
$G=E[s,x][\theta_1,\dots,\theta_r]$, whose singular locus is $V(J)$ for some
$J\neq0$, and $D=B[\theta_1,\dots,\theta_r]$. For a purely transcendental
extension $E'$ of $E$, the map $E\to E'$ is regular
\cite[Tag~07EQ]{stacks-project}, so a prime of $G\otimes_EE'\cong
E'[s,x][\theta_1,\dots,\theta_r]$ is regular exactly when its contraction to
$G$ lies outside $V(J)$ \cite[Thm.~23.7]{Mats}. This applies to the generic
fiber $D\otimes_Ak(s)$, a localization of $G\otimes_Ek$. For $\pi$ with
$n=n(\pi)>N$, the substitution $u_n=x-\pi y_\pi$ makes $D\otimes A_{(\pi)}$ a
localization of $(G\otimes_EE_0)_{(\pi)}[y_\pi]$ at a multiplicative set
containing $E_0[u_n]\setminus0$. So every prime of $D$ containing $\pi$ is
regular if its contraction to $G\otimes_EE_0$, which lies over
$\pi E_0[s,x]$, is. That contraction meets $G$ in $0$ if $\pi\notin E[s]$, and
in a prime over $\pi E[s,x]$ if $\pi\in E[s]$; as $J\cap E[s,x]\neq0$, it lies
in $V(J)$ for only finitely many $\pi$. So $\operatorname{Reg}(D)$ contains
$D(J\pi_1\cdots\pi_m)$ for finitely many $\pi_i$.
\end{proof}

\begin{remark}[Finite $p$-degree]\label{rem:finitepdeg}
The infinite $p$-degree of $k$ is essential in Example~\ref{ex:twistp}. Over $k[s]$ with $k$ of finite
$p$-degree, for instance finite, no ring built this way is Nagata, for any
choice of the $b_\pi$. Indeed, $\operatorname{Frac}(B)^{1/p}$ is finite over
$\operatorname{Frac}(B)$, and the integral closure of $B$ in it is $B^{1/p}$.
Modulo $\pi^{1/p}$ this ring becomes $(A/\pi)^{1/p}[y_\pi^{1/p}]$, while $B$
together with any finitely many elements of $B^{1/p}$ generates at most
$(A/\pi)^{1/p}[y_\pi]$ for all but finitely many $\pi$, because each element
of $B$ is constant modulo $\pi B$ for almost all $\pi$. So $B^{1/p}$ is not
finite over $B$.
\end{remark}

The local-to-global criteria of \cite[\S3.7]{DET-MLiflat} describe exactly what
is missing in these examples: openness of pure loci.

\begin{corollary}[Openness of pure loci]\label{cor:openpure}
\leavevmode
\begin{enumerate}[label=\textup{(\alph*)}]
  \item Let $R\to S$ be faithfully flat, with $S_\fm$ content over $R_\fm$ for
  every maximal ideal $\fm$ of $R$. If every $R$-linear map $R^n\to S$ has open
  pure locus, then $S$ is content over $R$. If $R$ is a Pr\"ufer domain, maps
  with $n=1$ suffice.
  \item Let $A\to B$ be faithfully flat, with $A_\fp\to B_\fp$ stably content
  for every prime $\fp$ of $A$ (for instance, $B_\fp$ a polynomial ring over
  $A_\fp$). Then $A\to B$ is stably content if and only if every $A$-linear map
  $A^n\to B$ has open pure locus.
\end{enumerate}
\end{corollary}

\begin{proof}
For flat modules, pure and cyclically pure loci agree
\cite[Lemma~3.3.1]{DET-MLiflat}. (a) For every prime $\fp\subseteq\fm$,
$S_\fp$ is a localization of $S_\fm$, so it is Ohm--Rush over $R_\fp$. By
\cite[Thm.~3.7.1(2)]{DET-MLiflat}, or \cite[Prop.~3.7.2]{DET-MLiflat} when $R$
is a Pr\"ufer domain, $S$ is Ohm--Rush over $R$. Proposition~\ref{prop:lg}
then shows that $S$ is content. (b) By Corollary~\ref{cor:C}, each $B_\fp$ is
Mittag-Leffler over $A_\fp$, and the fibers of $A\to B$, which are those of the
maps $A_\fp\to B_\fp$, are geometrically integral. So ($\delta$) holds, and by
Corollary~\ref{cor:C} again, $A\to B$ is stably content exactly when $B$ is
Mittag-Leffler, which by \cite[Thm.~3.7.1(1)]{DET-MLiflat} happens exactly when
every map $A^n\to B$ has open pure locus.
\end{proof}

Example~\ref{ex:twist} separates (a) from (b). Over the Pr\"ufer domain
$\mathbb{Z}$, every map $\mathbb{Z}\to B$ has open pure locus, and $B$ is
content, indeed Gaussian; but the map $\mathbb{Z}^2\to B$,
$(m,n)\mapsto m+nx$, has pure locus $\{(0)\}$, which is not open, and $B$ is not
stably content.

\begin{remark}[Finitely presented algebras]\label{rem:fpML}
The rings $B$ of Examples~\ref{ex:twist} and~\ref{ex:twistp} are not of
finite type over $A$; indeed they cannot be. For these rings, which are
polynomial rings locally on $A$, this is classical: by Bass, Connell and Wright
\cite{BaCoWr-locpoly}, a finitely presented algebra that is locally a
polynomial ring is the symmetric algebra of a finitely generated projective
module, hence projective (see also \cite[Cor.~2.5]{Ru-content}). More
generally, let $A\to B$ be flat and of finite
presentation, for instance of finite type with $A$ Noetherian. If $B_\fm$ is
Mittag-Leffler over $A_\fm$ for every maximal ideal $\fm$ of $A$, then $B$ is
projective, hence Mittag-Leffler, over $A$. Indeed, each $B_\fm$ is countably
generated (by the images of monomials), flat and Mittag-Leffler, hence
projective over $A_\fm$ \cite[Tag~059X]{stacks-project}. By a theorem of
Raynaud and Gruson \cite{GrRa-platitude}, in the form of
\cite[Tag~05MD]{stacks-project}, a flat, finitely presented algebra is
projective exactly when it is pure relative to the base. So $B_\fm$ is pure
relative to $A_\fm$. Purity along the fiber over a prime $\fp$ can be tested
over the henselization of $A_\fp$ \cite[Tag~05BB]{stacks-project}, so it
depends only on $A_\fp$. Hence $B$ is pure relative to $A$, and so it is
projective.

Finite presentation cannot be weakened to finite type. Let
$A=\prod_{n\in\N}\mathbb{F}_2$, $I=\bigoplus_{n\in\N}\mathbb{F}_2$, and
$B=A/I$. Since $A$ is von Neumann regular, every $A$-module is flat, and every
$B_\fm$ is $0$ or the field $A_\fm=\mathbb{F}_2$. But $B$ is not
Mittag-Leffler, since a finitely generated Mittag-Leffler module is finitely
presented \cite[Tag~059Q]{stacks-project} and $I$ is not finitely generated.
Nor is $B$ Ohm--Rush: the ideals $J_n=\{a\in A: a_i=0\text{ for }i<n\}$
satisfy $J_n+I=A$, so $1\in J_nB$ for every $n$, while $\bigcap_nJ_n=0$.
\end{remark}

\subsection*{Stable versions of the content conditions}

For a property P of ring maps, say that $A\to B$ is \emph{stably P} if
$R\to R\otimes_AB$ has property P, in particular is Ohm--Rush, for every
$A$-algebra $R$.

\begin{proposition}[Stable versions]\label{prop:stable}
Let $A\to B$ be flat.
\begin{enumerate}[label=\textup{(\alph*)}]
  \item If $A\to B$ is faithfully flat, the following are equivalent: $A\to B$
  is stably content; stably weak content; Mittag-Leffler with geometrically
  integral fibers.
  \item $A\to B$ is stably power-content exactly when it is Mittag-Leffler with
  geometrically reduced fibers.
\end{enumerate}
\end{proposition}

\begin{proof}
The key input is Proposition~\ref{prop:picavet}: a flat module is
Mittag-Leffler exactly when it stays Ohm--Rush after every base change. So in
each case the Ohm--Rush part of the stable condition is equivalent to $B$ being
Mittag-Leffler. Then $R\to R\otimes_AB$ is flat and Ohm--Rush for every $R$,
with fibers $\kappa(\mathfrak P)\otimes_{\kappa(\fp)}(\kappa(\fp)\otimes_AB)$.
\begin{itemize}
  \item[(a)] Content implies weak content. On the other hand, if
  $A\to B$ is stably weak content and $A\to K$ is a ring map to a field $K$,
  then $K\otimes_AB$ is a nonzero domain. Indeed, for nonzero $u,v$ we have
  $c(u)=c(v)=K$, so $\sqrt{c(uv)}=K$, hence $uv\neq0$. Thus the fibers are
  geometrically integral. Conversely, Mittag-Leffler with geometrically
  integral fibers gives stable content by Theorem~\ref{thm:B}.
  \item[(b)] Over a field $K$, every algebra is free and is its own only
  fiber, so by Remark~\ref{rem:power} a $K$-algebra is power-content exactly
  when it is reduced. Applied to the base changes $K\to K\otimes_AB$ for fields
  $K$ over $A$, stable power-content therefore gives geometrically reduced
  fibers. Conversely,
  geometrically reduced fibers make every fiber of $R\to R\otimes_AB$ reduced,
  so that by Remark~\ref{rem:power}, it is power-content.\qedhere
\end{itemize}
\end{proof}

In characteristic $p$, part (b) can be restated in terms of the relative
Frobenius. By a theorem of
Dumitrescu \cite[Thm.~3]{Dum-reduced} (see also
\cite[Thm.~2.2(b)]{DaOl-bnil}), a flat map of Noetherian rings has
geometrically reduced fibers exactly when its relative Frobenius stays
injective after every base change. So a flat Mittag-Leffler map $A\to B$ of
Noetherian $\mathbb{F}_p$-algebras is stably power-content exactly when its
relative Frobenius $F_{B/A}$ stays injective after every base change.

Pseudo-content has a stable version of the same kind. Its fiber condition
keeps geometric irreducibility, but replaces reducedness by a condition that
need only be checked over the residue field itself. Recall that an algebra $C$
over a field $k$ is \emph{geometrically irreducible} if $C\otimes_kK$ has a
unique minimal prime for every field extension $K/k$
\cite[Tag~00I2]{stacks-project}. It is enough to check this over the finite
separable extensions of $k$ \cite[Tag~038I]{stacks-project}.

\begin{lemma}\label{lem:geomprimary}
Let $k$ be a field and $C$ a nonzero $k$-algebra. The following are
equivalent:
\begin{enumerate}[label=\textup{(\arabic*)}]
  \item For every field extension $K/k$, every zero-divisor of $C\otimes_kK$ is
  nilpotent.
  \item For every finite separable extension $F/k$, every zero-divisor of
  $C\otimes_kF$ is nilpotent.
  \item Every zero-divisor of $C$ is nilpotent, and $C$ is geometrically
  irreducible over $k$.
\end{enumerate}
\end{lemma}

\begin{proof}
Two elementary facts will be used.
\begin{enumerate}[label=\textup{(F\arabic*)}]
  \item If every zero-divisor of a nonzero ring $D$ is nilpotent, then the
  nilradical of $D$ is prime. Indeed, if $(ab)^n=0$ and $b^n\neq0$, then $a^n$
  is a zero-divisor, so $a$ is nilpotent.
  \item The property ``every zero-divisor is nilpotent'' passes to subrings,
  since a zero-divisor of a subring is a zero-divisor of the ring. It also
  passes to directed unions, since a relation $ab=0$ holds in some member.
\end{enumerate}

(1)$\Rightarrow$(2) is clear. (2)$\Rightarrow$(3): taking $F=k$ gives the first
part. By (F1), $C\otimes_kF$ has a unique minimal prime for every
finite separable $F$, so $C$ is geometrically irreducible.

(3)$\Rightarrow$(1). Suppose first that $C$ is finitely generated over $k$, and
fix $K$. By (F1), the nilradical $P$ of $C$ is prime, so it is the
unique minimal prime of $C$. Every associated prime of $C$ consists of
zero-divisors, which are nilpotent, so it lies in $P$. Hence $P$ is the only
associated prime of $C$. The ring $C\otimes_kK$ is Noetherian and flat over
$C$, so by \cite[Thm.~23.2]{Mats} its associated primes are those of
$(C/P)\otimes_kK$. Put $D=C/P$ and $L=\operatorname{Frac}D$. The nonzero elements
of $D$ are nonzerodivisors on the flat $D$-module $D\otimes_kK$, so the
associated primes and the minimal primes of $D\otimes_kK$ correspond to those of
its localization $L\otimes_kK$. Choose a transcendence basis $T$ of $L$ over $k$;
it is finite because $D$ is a finitely generated $k$-algebra. Then $L\otimes_kK=L\otimes_{k(T)}(k(T)\otimes_kK)$ is finite and free
over $k(T)\otimes_kK$, a localization of $K[T]$ and hence regular. Each
localization of $L\otimes_kK$ at a prime is therefore flat and local over a
regular local ring, with closed fiber a localization of a finite-dimensional
algebra over a field, hence Artinian. Therefore $L\otimes_kK$ is Cohen--Macaulay
\cite[Cor.\ to Thm.~23.3]{Mats}, whence its associated primes are minimal. It
follows that every associated prime of $C\otimes_kK$ is minimal. Since $P\cdot(C\otimes_kK)$ is nilpotent, $C\otimes_kK$ has the same minimal
primes as $D\otimes_kK$, and by (3) there is only one, say $\mathfrak Q$. So
$\mathfrak Q$ is the only associated prime of $C\otimes_kK$, and every zero-divisor
lies in $\mathfrak Q$, the nilradical.

In general, $C$ is the directed union of its finitely generated subalgebras
$C_i$, and $C\otimes_kK$ is the directed union of the subrings $C_i\otimes_kK$.
Each $C_i$ satisfies (3). Its zero-divisors are nilpotent by (F2).
For every $K$, the nilradical of $C_i\otimes_kK$ is the contraction of the
nilradical of $C\otimes_kK$, which is prime, so $C_i$ is geometrically
irreducible. By the finite case and (F2), (1) holds for $C$.
\end{proof}

\begin{proposition}[Stable pseudo-content]\label{prop:stablepseudo}
Let $A\to B$ be flat. The following are equivalent:
\begin{enumerate}[label=\textup{(\arabic*)}]
  \item $R\to R\otimes_AB$ is pseudo-content for every $A$-algebra $R$.
  \item $B$ is Mittag-Leffler over $A$, and for every prime $\fp$ of $A$
  and every finite separable extension $F$ of $\kappa(\fp)$, every zero-divisor
  of $B\otimes_AF$ is nilpotent.
  \item $B$ is Mittag-Leffler over $A$, and every nonzero fiber
  $B\otimes_A\kappa(\fp)$ is geometrically irreducible over $\kappa(\fp)$ and has
  only nilpotent zero-divisors.
\end{enumerate}
\end{proposition}

\begin{proof}
For a field $K$ over $\kappa(\fp)$, $B\otimes_AK=(B\otimes_A\kappa(\fp))
\otimes_{\kappa(\fp)}K$. So (2)$\Leftrightarrow$(3) is
Lemma~\ref{lem:geomprimary}, applied to each nonzero fiber.

Assume (1). Every base change is Ohm--Rush, so $B$ is Mittag-Leffler by
Proposition~\ref{prop:picavet}. For a field $K$ over $A$, the only prime of $K$ is
$0$, so condition (4) of Proposition~\ref{prop:pseudo} says that every
zero-divisor of $K\otimes_AB$ is nilpotent. Taking $K=F$ gives (2).

Assume (3), and let $R$ be an $A$-algebra. Then $R\otimes_AB$ is flat over $R$,
and Ohm--Rush because $B$ is Mittag-Leffler. Its fiber over a prime $\mathfrak P$
of $R$ lying over $\fp$ is $\kappa(\mathfrak P)\otimes_{\kappa(\fp)}
(\kappa(\fp)\otimes_AB)$. This is zero or, by Lemma~\ref{lem:geomprimary}, has only
nilpotent zero-divisors. Proposition~\ref{prop:pseudo} gives (1).
\end{proof}

\emph{Faithful} flatness plays no role here, so fibers may be zero. Geometrically
integral means geometrically reduced and geometrically irreducible
\cite[Tag~038K]{stacks-project}. So Propositions~\ref{prop:stable} and~\ref{prop:stablepseudo} say that stably weak content is stably power-content
plus stably pseudo-content, the stable form of Proposition~\ref{prop:wcpp}.
Inseparable field extensions create nilpotents, which do not affect
pseudo-content: the fiber $L_n\otimes_kF$ in Example~\ref{ex:Ln} is not
reduced, but every zero-divisor in it is nilpotent.

The following two examples show that stable pseudo-content is strictly weaker
than stable content, even for faithfully flat algebras over a field $k$.
\begin{itemize}
  \item $k\to k[\varepsilon]/(\varepsilon^2)$ is stably pseudo-content. The
  algebra is free over $k$, its zero-divisors are the multiples of
  $\varepsilon$, which are nilpotent, and for every field $K\supseteq k$ the ring
  $K[\varepsilon]/(\varepsilon^2)$ has unique minimal prime $(\varepsilon)$.
  It is not even content, since it is not a domain.
  \item Suppose $k$ has characteristic $p$, let $s\in k$ be an element that is
  not a $p$-th power, and put $L=k(s^{1/p})$. Then $k\to L$ is
  content, since $L$ is a domain. It is stably pseudo-content, since $L$ is free
  over $k$ and purely inseparable, hence geometrically irreducible
  \cite[Tag~0G33]{stacks-project}. It is not stably content, since
  $L\otimes_kL\cong L[y]/((y-s^{1/p})^p)$ is not a domain.
\end{itemize}
The algebras $L_n$ of Example~\ref{ex:Ln} and of \cite[Example~4.10]{nmeSh-OR2}
behave like the second example (see Corollary~\ref{cor:pseudotwo} and the
paragraph after it).

Stable power-content is also strictly weaker than stable content. The extension
$\mathbb{R}\to\mathbb{C}$ is free with geometrically reduced fibers, so it is
stably power-content by Proposition~\ref{prop:stable}(b). It is content, since
$\mathbb{C}$ is a domain, but it is not stably content, since
$\mathbb{C}\otimes_{\mathbb{R}}\mathbb{C}\cong\mathbb{C}\times\mathbb{C}$ is not
a domain.

\begin{remark}[McCoy versions]\label{rem:mccoy}
An Ohm--Rush algebra $R\to S$ is \emph{McCoy} (see \cite{Mcc-divzero} or \cite[Def.~2.9]{Nas-Aus}) if whenever $fg=0$ with $g\neq0$,
some nonzero $r\in R$ has $r\,c(f)=0$. The residual version, in which
$R/I\to S/IS$ is McCoy for every ideal $I$, is studied in \cite{nme-McCoy}. Call $A\to B$ \emph{stably McCoy} if
$R\to R\otimes_AB$ is McCoy, in particular Ohm--Rush, for every $A$-algebra
$R$. Faithful flatness has to be assumed separately, since $A\to0$ is
vacuously stably McCoy.

For faithfully flat $A\to B$, being stably McCoy is equivalent to conditions
($\alpha$)--($\gamma$) of Corollary~\ref{cor:C}, and so is the version that uses only $A$-algebras
integral over $A$.
\begin{itemize}
  \item Content algebras are McCoy \cite[(6.1)]{OhmRu-content}, so ($\alpha$) implies stably
  McCoy.
  \item Conversely, over a field $K$ a nonzero $K$-algebra is McCoy exactly when
  it is a domain, because the $r$ in the definition is a unit, so $c(f)=0$ and
  $f=0$. Applied to the fields over $A$, this gives ($\delta$). For the integral
  version, apply it to $R=(A/\fp)[\alpha_1,\dots,\alpha_r]$ as in
  Proposition~\ref{prop:A} and localize at $R\setminus\{0\}$, which \cite[Lemma~3]{nme-McCoy} allows.
  \item The Ohm--Rush property over the finite extensions $A\ltimes A^n$ gives
  the Mittag-Leffler property by Proposition~\ref{prop:picavet}, and
  Theorem~\ref{thm:B} then gives ($\alpha$).
\end{itemize}

The polynomial version is strictly weaker, because a domain is vacuously
McCoy. For instance $\mathbb{R}[x_1,\dots,x_n]\to\mathbb{C}[x_1,\dots,x_n]$ is
McCoy for every $n$, but $\mathbb{R}\to\mathbb{C}$ is not even stably pseudo-content.
Likewise every polynomial extension of $k[x]\to k[x,y]/(y^2-x^3)$ is McCoy,
although that algebra is not even weak content \cite[Example~1]{nme-McCoy}.

Since content algebras are McCoy, Theorem~\ref{thm:main} also extends
\cite[Thm.~7]{nme-McCoy}: for a regular extension $L/K$ and any $K$-algebra $R$, Noetherian or
not, every zero-divisor $h$ of $R\otimes_KL$ has a nonzero $r\in R$ with
$rh=0$.
\end{remark}

\section{Polynomial extensions}\label{sec:poly}

This section asks how many polynomial variables are needed to detect the
conditions of Section~\ref{sec:gi}. One variable sees the fibers when the
residue fields are perfect (Remark~\ref{rem:onevar}), but it does not see the
Mittag-Leffler property (Example~\ref{ex:onevar}). Two variables see the
Ohm--Rush property of a flat module (Proposition~\ref{prop:ORtwo}), and hence
stable content (Theorem~\ref{thm:twovar}). The section then treats
pseudo-content (Corollary~\ref{cor:pseudotwo}), compares the conditions
(Remark~\ref{rem:howmany}), and shows that the Gaussian property in two
variables forces an isomorphism (Proposition~\ref{prop:gausstwo}). Throughout,
($\alpha$)--($\delta$) are the conditions listed before
Proposition~\ref{prop:A}.

\begin{remark}[One variable]\label{rem:onevar}
Since content passes to quotients, $A[x]\to B[x]$ is content exactly when
$R\to R\otimes_AB$ is content for every $A$-algebra $R$ generated by one
element. Likewise, ($\beta$) is the same
as content after every finitely generated base change.
\begin{itemize}
  \item \emph{Over a field $A=k$.} Here $k[x]$ is a principal ideal domain and
  $B[x]$ is free over it. By \cite[Prop.~5.1]{nmeSh-OR2}, $k[x]\to B[x]$ is content if and
  only if it is Gaussian, if and only if $\fm B[x]$ is prime for every maximal
  ideal $\fm$ of $k[x]$. The residue fields $k[x]/\fm$ are exactly the simple
  finite extensions of $k$. So $k[x]\to B[x]$ is content exactly when
  $B\otimes_kF$ is a domain for every simple finite extension $F/k$. When $B$
  is a field, this is \cite[Prop.~6.8]{nmeSh-OR2}.
  \item \emph{Over a general base.} If $A[x]\to B[x]$ is content, then $A\to B$
  is faithfully flat (take the quotient by $x$). Also $B\otimes_AF$ is a
  domain for every simple finite extension $F$ of every residue field: use
  $R=(A/\fp)[\alpha]$ and localize at $R\setminus\{0\}$. So if every residue
  field of $A$ is perfect, for instance if $A$ contains $\mathbb{Q}$, and $B$ is
  Mittag-Leffler, then content of $A[x]\to B[x]$ is equivalent to ($\alpha$)--($\gamma$)
  by Theorem~\ref{thm:B}, since finite extensions of perfect fields are
  simple. No Noetherian hypothesis is needed. The
  Mittag-Leffler hypothesis cannot be dropped: in Example~\ref{ex:onevar},
  with $A=\mathbb{Z}_{(p)}$, $A[x]\to B[x]$ is content but $B$ is not
  Mittag-Leffler, so $A\to B$ is not stably content.
\end{itemize}
\end{remark}

\begin{proposition}[Ohm--Rush in two variables]\label{prop:ORtwo}
Let $M$ be a flat $A$-module. The following are equivalent:
\begin{enumerate}[label=\textup{(\arabic*)}]
  \item $M$ is Mittag-Leffler.
  \item $M\otimes_AR$ is Ohm--Rush over $R$ for every $A$-algebra $R$.
  \item $M[x,y]=M\otimes_AA[x,y]$ is Ohm--Rush over $A[x,y]$.
\end{enumerate}
\end{proposition}

\begin{proof}
(1)$\Leftrightarrow$(2) is Proposition~\ref{prop:picavet}, and (2)$\Rightarrow$(3)
is clear. Assume (3). The degree-$d$ forms in $x$ and $y$ form a free
$A$-module $A[x,y]_d$ of rank $d+1$. For submodules $N_\alpha\subseteq
A[x,y]_d$, let $I_\alpha$ be the ideal of $A[x,y]$ they generate. Its degree-$d$
part is $N_\alpha$ and its lower-degree parts vanish. Since $M[x,y]$ is
Ohm--Rush, $(\bigcap I_\alpha)M[x,y]=\bigcap(I_\alpha M[x,y])$
\cite[(1.2)]{OhmRu-content}, and comparing degree-$d$ parts gives
$(\bigcap N_\alpha)\otimes M=\bigcap(N_\alpha\otimes M)$. Every free $A$-module
$F$ of finite rank is a direct summand of $A[x,y]_d\cong A^{d+1}$ for large $d$.
A family of submodules of $F$ is then a family of submodules of $A[x,y]_d$ with
the same intersection, and $N\otimes M\subseteq F\otimes M\subseteq
A[x,y]_d\otimes M$ for each submodule $N$ of $F$, since $M$ is flat. So the
same equality holds for submodules of every free module of finite rank. Hence
$M$ is intersection flat \cite[Rem.~4.2.3(c)]{DET-MLiflat}, and so
Mittag-Leffler, since it is flat \cite[Thm.~4.3.1]{DET-MLiflat}.
\end{proof}

One variable is not enough, even over $\mathbb{Z}_{(p)}$ and for an excellent
regular Noetherian algebra.

\begin{example}[One variable does not detect Mittag-Leffler]\label{ex:onevar}
Let $V$ be a DVR with uniformizer $\pi$, fraction field $K$, residue field $k$
and completion $\widehat V$, and let $\widehat K=\widehat V[1/\pi]$ be the
fraction field of $\widehat V$. Suppose $\widehat V$ contains elements $\hat
c_1,\hat c_2$ that are algebraically independent over $K$. This holds whenever
$V$ is countable, for instance $V=\mathbb{Z}_{(p)}$: then $\widehat V$ is
uncountable, while the algebraic closure of a countably generated field is
countable. In $\widehat K[u]$, with $u$ an indeterminate, put
\[
  w=\hat c_1+\hat c_2u,\qquad B=K[u,w]\cap\widehat V[u].
\]
Then:
\begin{enumerate}[label=\textup{(\arabic*)}]
  \item $B$ is a faithfully flat $V$-algebra, $B[1/\pi]=K[u,w]$ is a
  polynomial ring in two variables, and $B/\pi B=k[u]$. In particular, both
  fibers of $V\to B$ are geometrically integral.
  \item $B$ is a two-dimensional regular Noetherian UFD. If $K$ has
  characteristic $0$, then $B$ is excellent.
  \item $B$ is not Mittag-Leffler over $V$.
  \item $B[x]$ is Ohm--Rush over $V[x]$, and $V[x]\to B[x]$ is a content
  algebra.
  \item $B[x,y]$ is not Ohm--Rush over $V[x,y]$.
\end{enumerate}
For $V=\mathbb{Z}_{(p)}$ the residue fields $\mathbb{Q}$ and $\mathbb{F}_p$ are
perfect, so content of $V[x]\to B[x]$ does not force $B$ to be Mittag-Leffler even
under the hypotheses of Remark~\ref{rem:onevar}, and $V\to B$ is not stably
content (Corollary~\ref{cor:C}). As a module, $B$ is flat over $V$ and $B[x]$
is Ohm--Rush over $V[x]$, but $B$ is not Mittag-Leffler. So two variables are
needed in Proposition~\ref{prop:ORtwo}.
\end{example}

\begin{proof}
We regard elements of $K[u,w]$ as polynomials in $u$ over $\widehat K$. Choose
$a_n,b_n\in V$ with $\hat c_1-a_n,\hat c_2-b_n\in\pi^n\widehat V$, and put
$w_n=\pi^{-n}(w-a_n-b_nu)$. Then $w_n\in K[u,w]\cap\widehat V[u]=B$.
\begin{itemize}
  \item \emph{$u$ and $w$ are algebraically independent over $K$.} If
  $F(u,\hat c_1+\hat c_2u)=0$ with $F\in K[U,W]$, then
  $G(C_1,C_2,U)=F(U,C_1+C_2U)$ vanishes at $(\hat c_1,\hat c_2,u)$, which is
  algebraically independent over $K$. So $G=0$, and setting $C_2=0$ gives $F=0$.
  \item \emph{Purity.} $\widehat V[u]/B$ embeds in the $K$-vector space
  $\widehat K[u]/K[u,w]$, so it is torsion-free, hence flat over $V$. So $B$ is
  pure in $\widehat V[u]$, and $B\cap\pi^n\widehat V[u]=\pi^nB$ for all $n$.
\end{itemize}

(1) $B$ is torsion-free, hence flat over $V$. Every element of
$K[u,w]\subseteq\widehat V[u][1/\pi]$ has a multiple $\pi^NF$ in $\widehat V[u]$,
hence in $B$, so $B[1/\pi]=K[u,w]$. Since $V[u]\subseteq B$ maps onto
$\widehat V[u]/\pi\widehat V[u]=k[u]$, purity gives $B/\pi B=k[u]$, and $B$ is
faithfully flat. Both fibers are polynomial rings, hence geometrically
integral.

(2) We first describe the primes of $B$.
\begin{itemize}
  \item \emph{Primes containing $\pi$.} Since $B/\pi B=k[u]$, they are $\pi B$ and
  the ideals $\mathfrak m_g=\pi B+gB$, where $g\in V[u]$ lifts an irreducible
  polynomial of $k[u]$.
  \item \emph{Height-one primes not containing $\pi$.} Such a prime is
  $fK[u,w]\cap B$ with $f$ irreducible in $K[u,w]$. Multiplying by a power of
  $\pi$, we may assume that $f\in\widehat V[u]$ and that its coefficients are not
  all in $\pi\widehat V$. Then $f\in B$, and $fK[u,w]\cap B=fB$: if $fh\in B$
  with $h\in K[u,w]$, then $fh\in\widehat V[u]$, and Gauss's lemma over
  $\widehat V$ gives $h\in\widehat V[u]$, so $h\in B$. In particular $f$ is a
  prime element of $B$.
  \item \emph{The other primes not containing $\pi$.} They are $P=\mathfrak
  P\cap B$ with $\mathfrak P$ a maximal ideal of $K[u,w]$. We show
  $P+\pi B=B$. Otherwise $\pi$ is a nonunit of the domain $C=B/P$, which lies in
  the finite extension $L=K[u,w]/\mathfrak P$ of $K$. Then some valuation ring
  $O$ of $L$ contains $C$ and has $\pi$ in its maximal ideal. So $O\cap K=V$, the
  valuation of $O$ extends that of $V$, and $\widehat K$ embeds in the completion
  $\widehat L$ of $L$. Let $\alpha,\beta$ be the images of $u,w$ in $L$. Since
  $w_n\in B$, the element $\pi^{-n}(\beta-a_n-b_n\alpha)$ lies in $O$ for every
  $n$, and letting $n\to\infty$ in $\widehat L$ gives
  $\beta=\hat c_1+\hat c_2\alpha$. As $\alpha$ and $\beta$ are algebraic over
  $K$, $\hat c_1$ would be algebraic over $K(\hat c_2)$, a contradiction.
\end{itemize}

\emph{Noetherian.} By Cohen's theorem \cite[Tag~05KG]{stacks-project} it
suffices that every prime is finitely generated. This is clear for $0$, for
the primes containing $\pi$ and for the height-one primes. For $P=\mathfrak P\cap B$ as
above, choose $s\in B$ with $1-\pi s\in P$, and generators $g_1,\dots,g_r$ of
$\mathfrak P$ lying in $P$. For $x\in P$, some $\pi^Nx$ lies in
$(g_1,\dots,g_r)B$, and $x-(\pi s)^Nx$ is a multiple of $1-\pi s$. Hence
$P=(g_1,\dots,g_r,1-\pi s)B$.

\emph{UFD.} The element $\pi$ is prime, since $B/\pi B=k[u]$ is a domain, and
so is each normalized $f$ as above. Let $0\neq b\in B$, and factor
$b=cf_1^{e_1}\cdots f_r^{e_r}$ in $K[u,w]$ with $c\in K^\times$ and the $f_i$
normalized. By Gauss's lemma the product of the $f_i^{e_i}$ has coefficients not
all in $\pi\widehat V$. Since $b\in\widehat V[u]$, this forces
$c\in\widehat V\cap K=V$, so $c=\varepsilon\pi^m$ with $\varepsilon\in V^\times$
and $m\geq0$. Thus every nonzero nonunit of $B$ is a unit times a product of
prime elements, and $B$ is a UFD.

\emph{Regular of dimension two.} Localizations of $B$ at primes not containing
$\pi$ are localizations of $K[u,w]$, and at the maximal ones they have
dimension two. The local ring at $\pi B$ is a Noetherian local domain with a
nonzero principal maximal ideal, hence a DVR. The maximal ideal of
$B_{\mathfrak m_g}$ has the two generators $\pi$ and $g$, and the chain
$0\subsetneq\pi B\subsetneq\mathfrak m_g$ gives $\dim B_{\mathfrak m_g}\geq2$.
By Krull's height theorem $\dim B_{\mathfrak m_g}=2$, so $B_{\mathfrak m_g}$
is regular.

\emph{Excellence, when $K$ has characteristic $0$.} Being regular, $B$ is
universally catenary. By purity and since $V[u]$ maps onto $\widehat
V[u]/\pi^n\widehat V[u]$, the inclusion $B\subseteq\widehat V[u]$ induces
$B/\pi^nB\cong\widehat V[u]/\pi^n\widehat V[u]$ for every $n$. So for
$\mathfrak m=\mathfrak m_g$, the completion of $B_{\mathfrak m}$ is the
completion $\widehat R$ of $\widehat V[u]$ at $(\pi,g)$, compatibly with
$B\subseteq\widehat V[u]$. We check that the formal fibers of $B_{\mathfrak m}$
are geometrically regular; with the local rings of $K[u,w]$, this makes $B$ a
G-ring \cite[Tag~07PT]{stacks-project}.
\begin{itemize}
  \item Over a prime $P\ni\pi$, the formal fiber is a formal fiber of
  $(B/P)_{\mathfrak m}$, a local ring of a quotient of $B/\pi B=k[u]$, which
  is excellent.
  \item Over $P=0$, it is a localization of the regular ring $\widehat R$.
  \item Over a height-one prime $P=fB_{\mathfrak m}$ with $\pi\notin P$, where
  $f\in\widehat V[u]$ is normalized as in (2), it is a localization of
  $\widehat R/f\widehat R$ in which every prime is minimal. So it is regular
  if $\widehat R/f\widehat R$ is reduced. This ring is the completion of the
  local ring of $\widehat V[u]/(f)$ at $(\pi,g)$, and $\widehat V[u]$ is
  excellent, so it is reduced as soon as $f$ is squarefree in $\widehat V[u]$
  \cite[Tag~0AH2]{stacks-project}, or, as $f$ is not divisible by $\pi$, in
  $\widehat K[u]$.
  Write $f=F(u,\hat c_1+\hat c_2u)$ with $F\in K[U,W]$ irreducible of degree
  $d\geq1$. The polynomial $G=F(U,C_1+C_2U)\in K[C_1,C_2,U]$ is irreducible,
  since $C_1\mapsto W-C_2U$ turns it into $F$, and it has degree $d$ in $U$.
  As $K$ has characteristic $0$, $G$ and $\partial G/\partial U$ are coprime
  in $K(C_1,C_2)[U]$. Applying the embedding $K(C_1,C_2)\to\widehat K$ with
  $C_i\mapsto\hat c_i$ shows that $f$ and $df/du$ are coprime in $\widehat K[u]$.
\end{itemize}
The residue fields of the primes not containing $\pi$ have characteristic
$0$, so the regular fibers over them are geometrically regular
\cite[Tag~045K]{stacks-project}. For J-2 we use \cite[Tag~07PC]{stacks-project}
as in Example~\ref{ex:twist}. If $\pi\notin P$, then $\kappa(P)$ has
characteristic $0$, and $B/P$ works: $(B/P)[1/\pi]$ is of finite type over $K$,
so its regular locus is a nonempty open subset of $\operatorname{Spec}(B/P)$.
For $P=\pi B$ take the integral closure of $k[u]$ in the given purely
inseparable extension of $k(u)$, and for $P$ maximal take that extension
itself.

(3) Suppose $B$ were Mittag-Leffler over $V$. By the Gruson--Raynaud result
recalled in Section~\ref{sec:defs}, the elements $1,u,w$ lie in a pure
submodule $Q\subseteq B$ that is free of finite rank. Purity gives
$Q\cap\pi^nB=\pi^nQ$, so $B/Q$ is torsion-free. Since
$\pi^nw_n=w-a_n-b_nu\in Q$, every $w_n$ lies in $Q$. Now $Q\cap(K+Ku+Kw)$ is a
finitely generated $V$-module, so its elements have bounded denominators in the
basis $1,u,w$. But the coefficient of $w$ in $w_n$ is $\pi^{-n}$.

(4) Since $B$ is pure in $\widehat V[u]$, $B[x]$ is pure in $\widehat
V[u,x]=\bigoplus_j\widehat V[x]u^j$ as a $V[x]$-module. Let $J$ be an ideal of
$V[x]$, and write $h\in B[x]$ as $h=\sum_jh_ju^j$ with $h_j\in\widehat V[x]$.
Then $h\in JB[x]$ exactly when every $h_j$ lies in $J\widehat V[x]$. Put
$I=(h_j)_j\widehat V[x]$. As $\widehat V[x]$ is faithfully flat over $V[x]$, we
have $J\widehat V[x]\cap V[x]=J$, so every such $J$ contains $I\cap V[x]$.
Hence $h$ has a content, namely $I\cap V[x]$, as soon as $I$ is extended from
$V[x]$.

To see that $I$ is extended, assume $h\neq0$ and write $h=F(x,u,w)$ with
$F\in K[x][U,W]$. Let $g\in K[x]$ be a gcd of the coefficients of $F$, scaled to
be primitive in $V[x]$, and write $F=gF'$. Then $h_j=gh'_j$, where the $h'_j$
are the $u$-coefficients of $F'(x,u,w)$, and $h'_j\in\widehat V[x]$ by Gauss's
lemma over $\widehat V$. The $h'_j$ have no common root $\theta$ in an algebraic
closure $\Omega$ of $\widehat K$.
\begin{itemize}
  \item Otherwise $F'(\theta,u,\hat c_1+\hat c_2u)=0$ in $\Omega[u]$. Since the
  coefficients of $F'$ have no common root, $F'(\theta,U,W)\neq0$, and so
  $W-\hat c_1-\hat c_2U$ divides $F'(\theta,U,W)$ in $\Omega[U,W]$.
  \item Let $E\subseteq\Omega$ be the algebraic closure of $K(\theta)$.
  Irreducible polynomials over $E$ stay irreducible over $\Omega$, so some
  multiple $\lambda(W-\hat c_1-\hat c_2U)$ with $\lambda\in\Omega^\times$ has
  coefficients in $E$. Its coefficient of $W$ shows $\lambda\in E$, and then
  $\hat c_1,\hat c_2\in E$.
  \item But $E$ has transcendence degree at most $1$ over $K$, a
  contradiction.
\end{itemize}
So the $h'_j$ generate the unit ideal of $\widehat K[x]$, and
$I'=(h'_j)_j\widehat V[x]$ contains some $\pi^d$. Since $\widehat
V[x]/\pi^d\widehat V[x]=V[x]/\pi^dV[x]$, this gives
$I'=(I'\cap V[x])\widehat V[x]$. Hence $I=gI'$ is extended too. So $B[x]$ is
Ohm--Rush over $V[x]$. It is faithfully flat over $V[x]$ by base change. Its
fiber over a prime $\mathfrak q$ of $V[x]$ lying over $\fp$ is
$(B\otimes_V\kappa(\fp))\otimes_{\kappa(\fp)}\kappa(\mathfrak q)$, a polynomial
ring over $\kappa(\mathfrak q)$ by (1). So Theorem~\ref{thm:gi} makes
$V[x]\to B[x]$ content.

(5) Put $h=w-x-yu\in B[x,y]$ and $J_n=(x-a_n,\,y-b_n,\,\pi^n)\subseteq V[x,y]$.
Then $h=\pi^nw_n-(x-a_n)-(y-b_n)u$ lies in $J_nB[x,y]$. An element $G\in V[x,y]$
lies in $J_n$ exactly when $G(a_n,b_n)\in\pi^nV$, so $G\in\bigcap_nJ_n$ forces
$G(\hat c_1,\hat c_2)=0$, hence $G=0$. So $c(h)=0$ while $h\neq0$.
\end{proof}

\begin{theorem}[Two variables suffice for stable content]\label{thm:twovar}
Let $A\to B$ be a ring map, and fix $n\geq2$. Then
$A[x_1,\dots,x_n]\to B[x_1,\dots,x_n]$ is content if and only if $A\to B$ is
stably content.
\end{theorem}

\begin{proof}
Stably content implies content in $n$ variables. Conversely, suppose
$A[x_1,\dots,x_n]\to B[x_1,\dots,x_n]$ is content. Content passes to quotients
\cite[Prop.~3.6(3)]{nmeSh-OR2}, so killing $x_3,\dots,x_n$ shows that
$A[x,y]\to B[x,y]$ is content, where $x=x_1$ and $y=x_2$. Then $B[x,y]$ is
faithfully flat over $A$ and contains $B$ as an $A$-module direct summand, so
$B$ is faithfully flat over $A$.

\emph{Mittag-Leffler.} Since $B[x,y]$ is content, hence Ohm--Rush, over
$A[x,y]$, $B$ is Mittag-Leffler by Proposition~\ref{prop:ORtwo}.

\emph{Fibers.} Let $\fp$ be a prime of $A$, put $K=\kappa(\fp)$ and
$C=B\otimes_AK$, and let $F$ be a finite extension of $K$. By
\cite[Thm.~1.1]{Ku-badplaces} there is a valuation ring $V$ of the rational
function field $K(s,t)$ that contains $K$ and has residue field $F$. Replacing
$s$ or $t$ by its inverse if necessary, we may assume $s,t\in V$. The ring map
$A[x,y]\to V$ with $x\mapsto s$ and $y\mapsto t$ has image $(A/\fp)[s,t]$,
whose fraction field is $K(s,t)$. By Theorem~\ref{thm:fiber},
(1)$\Rightarrow$(4), the ring $B[x,y]\otimes_{A[x,y]}\kappa(V)=C\otimes_KF$ is
a domain. Since $C\otimes_K\overline K$ is the directed union of these rings,
it is a domain too. So the fibers of $A\to B$ are geometrically integral, and
Theorem~\ref{thm:B} applies.
\end{proof}

For a field extension $L/K$ and $2\leq m\leq n$, it follows that
$K[x_1,\dots,x_m]\to L[x_1,\dots,x_n]$ is content exactly when $L/K$ is regular:
take $B=L[x_{m+1},\dots,x_n]$. One variable is not enough, by
\cite[Example~4.10]{nmeSh-OR2}. Neither is weak content in any fixed number of
variables, by Example~\ref{ex:Ln}.

The algebra of Example~\ref{ex:onevar} shows that the Mittag-Leffler hypothesis in
Corollary~\ref{cor:pseudotwo}(a) below cannot be dropped: $V[x]\to B[x]$ is content,
hence pseudo-content, but $V\to B$ is not stably pseudo-content, since stable
pseudo-content forces Mittag-Leffler (Proposition~\ref{prop:stablepseudo}).

For pseudo-content one variable already sees the fibers, because the fiber
condition of Proposition~\ref{prop:stablepseudo} involves only finite separable
extensions, and these are simple.

\begin{corollary}[Pseudo-content in polynomial extensions]\label{cor:pseudotwo}
Let $A\to B$ be flat.
\begin{enumerate}[label=\textup{(\alph*)}]
  \item If $A[x]\to B[x]$ is pseudo-content, then every nonzero fiber
  $B\otimes_A\kappa(\fp)$ is geometrically irreducible over $\kappa(\fp)$ and has
  only nilpotent zero-divisors. If moreover $B$ is Mittag-Leffler over $A$, then
  $A\to B$ is stably pseudo-content.
  \item For $n\geq2$, $A[x_1,\dots,x_n]\to B[x_1,\dots,x_n]$ is pseudo-content if
  and only if $R\to R\otimes_AB$ is pseudo-content for every $A$-algebra $R$.
  \item Let $L/K$ be a field extension, and let $1\leq m\leq n$. Then
  $K[x_1,\dots,x_m]\to L[x_1,\dots,x_n]$ is pseudo-content if and only if every
  element of $L$ separably algebraic over $K$ lies in $K$, that is, $L/K$ is
  primary in the sense of \cite[Def.~4.7]{nmeSh-OR2}.
\end{enumerate}
\end{corollary}

\begin{proof}
(a) Let $\fp$ be a prime of $A$, and let $F=\kappa(\fp)(\alpha)$ be
a finite simple extension. The kernel $\mathfrak q$ of the map $A[x]\to F$ with
$x\mapsto\alpha$ is a prime with $\kappa(\mathfrak q)=F$, and the fiber of
$A[x]\to B[x]$ over $\mathfrak q$ is $B\otimes_AF$. By
Proposition~\ref{prop:pseudo}, every zero-divisor of $B\otimes_AF$ is nilpotent.
Every finite separable extension is simple, so Lemma~\ref{lem:geomprimary}
gives the first statement, and Proposition~\ref{prop:stablepseudo} the second.

(b) One direction is the base change $R=A[x_1,\dots,x_n]$. Conversely, the
quotient by $(x_3,\dots,x_n)$ shows that $B[x,y]$ is Ohm--Rush over $A[x,y]$
\cite[Lemma~3.5]{nmeSh-OR2}, so $B$ is Mittag-Leffler by
Proposition~\ref{prop:ORtwo}. The fibers are handled as in (a), using the prime
$\mathfrak q$ with $x_1\mapsto\alpha$ and $x_i\mapsto0$ for $i\geq2$.
Proposition~\ref{prop:stablepseudo} finishes the proof.

(c) Suppose every element of $L$ separably algebraic over $K$ lies in $K$.
Then $L$ is geometrically irreducible over $K$ \cite[Tag~0G33]{stacks-project}.
Put $B=L[x_{m+1},\dots,x_n]$, which is free over $K$. For a field $K'\supseteq K$,
$B\otimes_KK'=(L\otimes_KK')[x_{m+1},\dots,x_n]$, whose nilradical $N[x_{m+1},\dots,x_n]$
is prime, where $N$ is the nilradical of $L\otimes_KK'$. Thus $B$ is a geometrically
irreducible domain, $K\to B$ is stably pseudo-content by
Proposition~\ref{prop:stablepseudo}, and the base change to $K[x_1,\dots,x_m]$ is the
map in question. Conversely, the fibers of the map over the primes $\mathfrak q$
of (a), with $x_1\mapsto\alpha$ and $x_i\mapsto0$ for $2\leq i\leq m$, are
$B\otimes_KF\supseteq L\otimes_KF$. So every zero-divisor of $L\otimes_KF$ is
nilpotent for every finite separable $F/K$. By Lemma~\ref{lem:geomprimary}, $L$ is
geometrically irreducible over $K$, and \cite[Tag~0G33]{stacks-project} finishes
the proof.
\end{proof}

So a field extension $L/K$ gives three thresholds for
$K[x_1,\dots,x_m]\to L[x_1,\dots,x_n]$ with $m\geq1$. The map is pseudo-content
exactly when $L/K$ is primary. It is content for $m=1$ exactly when $K$ is
algebraically closed in $L$ \cite[Prop.~6.8]{nmeSh-OR2}. It is content for
$m\geq2$ exactly when $L/K$ is regular (Theorem~\ref{thm:twovar}). For
instance, if $s\in K$ is not a $p$-th power and $L=K(s^{1/p})$, then
$K[x]\to L[x]$ is pseudo-content but not weak content: over $(x^p-s)$ the
fiber is $L\otimes_KL\cong L[y]/((y-s^{1/p})^p)$. The algebras of
\cite[Example~4.10]{nmeSh-OR2} and Example~\ref{ex:Ln} have $K$ algebraically
closed in $L$. So they are pseudo-content in every number of variables, though
not weak content in two, respectively $n+1$, variables.

\begin{remark}[How many variables?]\label{rem:howmany}
A valuation ring of $K(x)$ that contains $K$ has residue field $K(x)$, $K$, or
$K[t]/(h)$ for an irreducible $h$, i.e., either $K(x)$ or a simple extension of $K$. Valuation rings of
$K(x,y)$ reach every finite extension of $K$ \cite[Thm.~1.1]{Ku-badplaces}.
Points of $\operatorname{Spec}K[x_1,\dots,x_n]$, by contrast, have residue
fields generated by $n$ elements. So the number of variables needed to detect a
property after every base change depends on where its failures appear:
\begin{center}\smallskip
\small
\begin{tabular}{>{\raggedright\arraybackslash}p{4.3cm}>{\raggedright\arraybackslash}p{4.4cm}>{\raggedright\arraybackslash}p{4.6cm}}
\hline
Failures seen at & Example & Variables needed\\
\hline
points of $\operatorname{Spec}$, separable residue extensions & irreducible
fibers; pseudo-content, given Mittag-Leffler & $1$ (Corollary~\ref{cor:pseudotwo})\\
points of $\operatorname{Spec}$, inseparable residue extensions & weak content;
power-content & no fixed number (Example~\ref{ex:Ln})\\
valuation rings, or points of blowups & content & $2$
(Theorem~\ref{thm:twovar})\\
\hline
\end{tabular}
\smallskip
\end{center}
In the first row, the fibers of $A[x]\to B[x]$ over closed points of
$\kappa(\fp)[x]$ are $(B\otimes_A\kappa(\fp))\otimes F$ with $F$ simple over
$\kappa(\fp)$. By the primitive element theorem, every finite separable
extension is simple, and irreducibility
over all of them is geometric irreducibility \cite[Tag~038I]{stacks-project}.
By Lemma~\ref{lem:geomprimary} the fiber condition for stable pseudo-content is of
the same kind. In
the second row, $k[x_1,\dots,x_n]\to L_n[x_1,\dots,x_n]$ is weak content, hence
power-content (Remark~\ref{rem:power}), but in $n+1$ variables a fiber
$L_n\otimes F$ is non-reduced. In the third row, when $B$ is
Mittag-Leffler, one variable can fail only because of finite extensions that are
not simple (Remark~\ref{rem:onevar}), which exist only over imperfect fields. Without that hypothesis it can also fail
through the Ohm--Rush property (Example~\ref{ex:onevar}).

The Ohm--Rush property of a flat module also needs two variables
(Proposition~\ref{prop:ORtwo}), but for a different reason: the forms of degree $d$
in two variables have rank $d+1$, while in one variable they have rank one. The
property over $A$ itself is not enough: $k[[x]]$ is Ohm--Rush over $k[x]_{(x)}$,
but $k[[x]][y]$ is not Ohm--Rush over $k[x]_{(x)}[y]$
\cite[Ex.~4.3.11]{DET-MLiflat}. Nor is one variable: in
Example~\ref{ex:onevar}, $B[x]$ is Ohm--Rush over $V[x]$ but $B$ is not
Mittag-Leffler.

\end{remark}

For the Gaussian property, two variables suffice and one does not, but two
already force $B=A$.

\begin{proposition}[Gaussian in two variables]\label{prop:gausstwo}
Let $A\to B$ be a ring map. If $A[x,y]\to B[x,y]$ is Gaussian, then $A\to B$ is
an isomorphism.
\end{proposition}

\begin{proof}
Let $\fp$ be a prime of $A$, and put $K=\kappa(\fp)$ and
$C=B\otimes_AK$. As in the proof of Proposition~\ref{prop:A}, $K[x,y]\to C[x,y]$
is Gaussian \cite[Props.~3.3 and~3.6(4)]{nmeSh-OR2}. Suppose $a\in C\setminus K$, and
let $f=x+ay$ and $g=x-ay$. Then $c(f)=c(g)=(x,y)$, so $xy\in c(f)c(g)$. But
$fg=x^2-a^2y^2$, so $c(fg)\subseteq(x^2,y^2)$, a contradiction. So $C=K$. By
Proposition~\ref{prop:ORtwo}, $B$ is Mittag-Leffler over $A$. To show that $A\to B$
is surjective we may assume $A$ is local, with maximal ideal $\fm$. Let $b\in B$.
Then $1$ and $b$ lie in a pure submodule $P\subseteq B$ that is free of finite rank
(Section~\ref{sec:defs}). Since $P/\fm P$ embeds in $B/\fm B=A/\fm$ and contains
the image of $1$, which is nonzero, $P$ is generated by $1$, and $b\in A$.
\end{proof}

In one variable, $K[x]\to L[x]$ is Gaussian whenever $K$ is algebraically closed
in $L$ (Remark~\ref{rem:onevar}).

\appendix

\section{Summary}\label{sec:status}

This appendix lists, paper by paper, the questions and loose ends from earlier
work that the results above settle, and then tabulates what is proved and what
fails. Item numbers such as ``Question~5.1'' refer to the paper under
discussion.

\subsection*{Relation to \texorpdfstring{\cite{Ru-content}}{[Rus78]}}

Rush poses no explicit questions, but three of his remarks are settled here. He
lists, as additional properties of content algebras, that primary ideals extend
to primary ideals, that primary decompositions extend, and that lengths are
preserved \cite[\S1]{Ru-content}; by Corollary~\ref{cor:primary}, faithfully
flat weak content algebras already have all three. He proposes $k[u,v][[X]]$
as a flat weak content algebra over $k[u,v]$ that is not content; it is in fact
content \cite{nmeSh-DMpower}, but Examples~\ref{ex:onedim} and~\ref{ex:Ln}
give what he was after. Finally, his observation that flat weak content
algebras over a Pr\"ufer domain are content is the case of
Theorem~\ref{thm:fiber} in which every blowup along a nonzero finitely
generated ideal is an isomorphism.

\subsection*{Questions from \texorpdfstring{\cite{nmeSh-OR}}{[ES16b]}}

\cite[Question~5.1]{nmeSh-OR} asks whether, for faithfully flat algebras, either
implication in content $\Rightarrow$ semicontent $\Rightarrow$ weak content can
be reversed. The second can and the first cannot. Weak content and semicontent
coincide by Theorem~\ref{thm:ws}. The algebras of
Example~\ref{ex:onedim}, over one-dimensional Noetherian local domains of every
characteristic, are semicontent but not content, and so are those of
Example~\ref{ex:Ln}, which are polynomial rings over a field extension $L/K$
with $K$ algebraically closed in $L$.

\cite[Question~5.2]{nmeSh-OR} asks whether content algebras are transitive. They
are, by Corollary~\ref{cor:trans}, which also settles
\cite[Example~3.11]{nmeSh-OR}.

\subsection*{Questions from \texorpdfstring{\cite{nmeSh-OR2}}{[ES19]}}

The local--global question after \cite[Prop.~3.3]{nmeSh-OR2} is settled by
Proposition~\ref{prop:lg}.

Theorems~\ref{thm:main} and~\ref{thm:twovar} and Proposition~\ref{prop:sharp} settle
the base-change questions about field extensions in \cite[\S4]{nmeSh-OR2}. For a field extension
$L/K$, the maps $K[x_1,\dots,x_m]\to L[x_1,\dots,x_n]$ are content for all
$0\leq m\leq n$ exactly when $L/K$ is regular. Otherwise none of those with $m\geq2$ is content,
and once $m$ is large they are not even weak content.

Here $L/K$ is \emph{regular} if $K$ is algebraically closed in $L$ and $L/K$ is
separable. Separability is the same as formal smoothness \cite[Thm.~26.9]{Mats},
and also the same as b-nil formal smoothness \cite[Cor.~3.25]{DaOl-bnil}. For finitely generated $L$, separable means $L$ has a separating
transcendence basis over $K$. $L/K$ is regular exactly when
$L\otimes_K\overline{K}$ is a domain, so Theorem~\ref{thm:main} applies to $A=L$ and to
$A=L[x_{m+1},\dots,x_n]$. The numbers in the following list are those of \cite{nmeSh-OR2}.

\begin{enumerate}[label=\textbf{\arabic*.},leftmargin=*,itemsep=0.6em]
\item \textbf{Question before Example 4.10.}
\emph{In \cite{nmeSh-OR2}:} if $K$ is algebraically closed in $L$, is $L[x_1,\dots,x_n]$
content over $K[x_1,\dots,x_n]$ for every $n$? Yes for $n=1$ (Prop.~6.8), no for
$n=2$ (Example~4.10).\\
\emph{Here:} for each fixed $n\geq2$, yes exactly when $L/K$ is also separable
(Theorem~\ref{thm:twovar}). In particular, yes for every $n$ when $K$ is perfect.
In Example~4.10, with $K=\mathbb{F}_p(s,t)$ and
$L=\operatorname{Frac}K[a,b]/(sa^p+tb^p-1)$, the extension is not separable:
over $F=K(s^{1/p},t^{1/p})$, $sa^p+tb^p-1=(s^{1/p}a+t^{1/p}b-1)^p$, so
$L\otimes_KF$ is not reduced. This is Proposition~\ref{prop:sharp} with $r=2$
and $\fm=(x^p-s,\,y^p-t)$. For $n=1$, $L\otimes_KK(\alpha)$ is a field for
every simple finite extension $K(\alpha)$, because the minimal polynomial of
$\alpha$ stays irreducible over $L$, so Proposition~\ref{prop:sharp} needs
$r\geq2$.

\item \textbf{Question after Cor.~4.6, and Prop.~4.8.}
\emph{In \cite{nmeSh-OR2}:} can $K$ fail to be algebraically closed while
$K[x_1,\dots,x_m]\to L[x_1,\dots,x_n]$ is semicontent? Prop.~4.8: yes when
$L/K$ is separable and primary.\\
\emph{Here:} separable and primary implies regular, so these maps are content.
Conversely, they are semicontent for all $m\leq n$ and all $n$ only if $L/K$ is
regular. But separability is not needed for a fixed $n$: the extension
$L_n/k$ of Example~\ref{ex:Ln} is not separable, and
$k[x_1,\dots,x_m]\to L_n[x_1,\dots,x_n]$ is semicontent for all $m\leq n$.
Being primary alone is exactly what pseudo-content needs: for $1\leq m\leq n$,
these maps are pseudo-content if and only if $L/K$ is primary
(Corollary~\ref{cor:pseudotwo}).

\item \textbf{Cor.~4.6 and Prop.~4.11.}
\emph{In \cite{nmeSh-OR2}:} if $K$ is algebraically closed, the maps are
semicontent (Cor.~4.6); if $L/K$ is purely transcendental, $A\otimes_KL$ is
content over any $A\supseteq K$ (Prop.~4.11).\\
\emph{Here:} these, and Prop.~4.8 with Lemma~4.9, are special cases of
Theorem~\ref{thm:main}, at the content level and over any base ring. In
particular, when $K$ is algebraically closed, $R\otimes_KL$ is content over
every $K$-algebra $R$.
\end{enumerate}

\subsection*{Questions from \texorpdfstring{\cite{nmeSh-OR3}}{[ES21]}}

\cite[\S3]{nmeSh-OR3} shows that the Ohm--Rush property of a faithfully flat
algebra can be checked at the maximal ideals over a Dedekind domain when the
algebra is Noetherian, and over a one-dimensional domain when the algebra is a
Noetherian domain. It asks whether these Noetherian hypotheses can be dropped,
and its Example~3.8, built on the ring of Eakin and Silver, shows that they
cannot. Example~\ref{ex:twist} shows that the restriction to dimension one
cannot be dropped either: $\mathbb{Z}[t]\to B[t]$ is a faithfully flat map of
excellent regular rings, and $B[t]$ is a domain that becomes a polynomial ring
in one variable after localizing at any maximal ideal of $\mathbb{Z}[t]$, yet it
is not Ohm--Rush. The same example, and Example~\ref{ex:twistp} in positive
characteristic, show that the Mittag-Leffler property cannot be checked
locally either, even for excellent regular rings. Together with openness of pure
loci it can \cite[Thm.~3.7.1]{DET-MLiflat}, which gives
Corollary~\ref{cor:openpure}; and for flat, finitely presented algebras it can
(Remark~\ref{rem:fpML}).

\subsection*{Relation to \texorpdfstring{\cite{nme-McCoy}}{[Eps22a]}}

Theorem~\ref{thm:ws} removes the Noetherian hypothesis from the equivalence of
weak content and semicontent in \cite[Thm.~6]{nme-McCoy}. By that theorem,
Example~\ref{ex:onedim}, which lies over a Noetherian ring, is a faithfully
flat residually McCoy algebra that is not content. Finally, Theorem~\ref{thm:main} extends
\cite[Thm.~7]{nme-McCoy} to base rings that are not Noetherian
(Remark~\ref{rem:mccoy}).

\subsection*{Questions from \texorpdfstring{\cite{Pic-contenu}}{[Pic85]} and \texorpdfstring{\cite{DET-MLiflat}}{[DET26]}}

Picavet \cite[Prop.~6]{Pic-contenu} states that a flat module is
Mittag-Leffler exactly when it stays Ohm--Rush after every base change, but when
contacted decades later he could no longer vouch for some steps of his proof, and \cite[Remark~4.3.17]{DET-MLiflat} leaves open
whether intersection flatness is equivalent to flatness together with the
Ohm--Rush property after every base change, beyond Noetherian local rings.
Proposition~\ref{prop:picavet} and Remark~\ref{rem:picavet} clarify Picavet's
proof over any ring, which answers \cite[Remark~4.3.17]{DET-MLiflat}
positively. By Proposition~\ref{prop:ORtwo}, the single base change to
$A[x,y]$ already suffices.

\subsection*{Relation to \texorpdfstring{\cite{DEST1}}{[DEST25]}}

\cite{DEST1} introduces Frobenius Ohm--Rush (FOR), F-intersection flat, and
FORT rings. Proposition~\ref{prop:noethFOR} shows that a Noetherian FOR ring is
a product of a regular ring and finitely many Artinian local rings, and that
$F_*R$ is then pseudo-content. The ring $k[x]/(x^2)$ is FOR but neither
F-intersection flat nor FORT (Section~\ref{sec:pointwise}). Without the
Noetherian hypothesis, $F_*R$ need not be pseudo-content
(Example~\ref{ex:prodFOR}).

\subsection*{Tables}

The tables below record what is proved and what fails. Algebras
$R\to S$ are faithfully flat and Ohm--Rush unless a row says otherwise.
``Here'' marks results proved in this paper. The fiber conditions are
tabulated after Corollary~\ref{cor:grow}.

\newcolumntype{L}[1]{>{\raggedright\arraybackslash}p{#1}}

{\small
\begin{longtable}{L{5.0cm}L{1.5cm}L{8.3cm}}
\multicolumn{3}{l}{\normalsize\textbf{Table 1. Pointwise conditions, over any base.}}\\[2pt]
\hline
Implication & Status & Proof or counterexample\\
\hline
\endfirsthead
\hline
Implication & Status & Proof or counterexample\\
\hline
\endhead
Gaussian $\Rightarrow$ content & True & Dedekind--Mertens with $n=1$\\
content $\Rightarrow$ Gaussian & False & $k[s,t]\to k[s,t][x]$ with $f=s+tx$, $g=s-tx$: $st\in c(f)c(g)$, but $c(fg)=(s^2,t^2)$\\
content $\Leftrightarrow$ $c(f)c(g)$ integral over $c(fg)$ for all $f,g$ & True & Theorem~\ref{thm:fiber} (here)\\
content $\Rightarrow$ weak content & True & \cite[Prop.~2.4]{nmeSh-OR2}\\
weak content $\Rightarrow$ content & False & Example~\ref{ex:onedim} (one-dimensional Noetherian local base, every characteristic, residue field growth $k\subset k(\alpha)$); Example~\ref{ex:Ln}, $n\geq2$ (regular base, characteristic $p$)\\
flat weak content over a Pr\"ufer domain $\Rightarrow$ content & True & \cite[\S1]{Ru-content}; the case of Theorem~\ref{thm:fiber} in which the blowups are isomorphisms\\
weak content $\Leftrightarrow$ semicontent & True & \cite[Prop.~2.4]{nmeSh-OR2} ($\Leftarrow$); Theorem~\ref{thm:ws} ($\Rightarrow$, here)\\
weak content $\Leftrightarrow$ residually McCoy for primes & True & Theorem~\ref{thm:ws} (here), extending \cite[Thm.~6]{nme-McCoy}\\
weak content $\Rightarrow$ power-content & True & \cite[Prop.~4.6]{nmeSh-OR3}\\
power-content $\Rightarrow$ weak content & False & \cite[Ex.~4.5]{nmeSh-OR3}, $R[x,y]/(xy)$\\
flat: power-content $\Leftrightarrow$ reduced fibers & True & Remark~\ref{rem:power} (here), by the argument of \cite[Prop.~4.6]{nmeSh-OR3}\\
pseudo-content $\Rightarrow$ primary ideals extend to primary ideals (or to $S$); for flat $S$, $\Leftrightarrow$, and both $\Leftrightarrow$ zero-divisors of fibers are nilpotent & True & Proposition~\ref{prop:pseudo} (here)\\
flat: weak content $\Rightarrow$ pseudo-content & True & Proposition~\ref{prop:wcpseudo} (here)\\
weak content $\Leftrightarrow$ power-content and pseudo-content & True & Proposition~\ref{prop:wcpp} (here)\\
pseudo-content $\Rightarrow$ power-content & False & $k\to k[\varepsilon]/(\varepsilon^2)$; Frobenius of a regular ring of positive dimension, when Ohm--Rush (Proposition~\ref{prop:frob})\\
power-content $\Rightarrow$ pseudo-content & False & \cite[Ex.~4.5]{nmeSh-OR3}, $R[x,y]/(xy)$; Proposition~\ref{prop:wcpp}\\
Frobenius $F_*R$, $R$ of characteristic $p$: flat and Ohm--Rush $\Rightarrow$ pseudo-content; for Noetherian $R$, pseudo-content $\Leftrightarrow$ Ohm--Rush & True & Propositions~\ref{prop:frob} and~\ref{prop:noethFOR} (here)\\
relative Frobenius $F_{S/R}\colon F_*R\otimes_RS\to S$ flat and Ohm--Rush $\Rightarrow$ pseudo-content; in particular when $R\to S$ is b-nil formally smooth & True & after Proposition~\ref{prop:frob} (here), with \cite[Prop.~3.9]{DaOl-bnil}\\
Frobenius $F_*R$: Ohm--Rush $\Rightarrow$ pseudo-content & False & Example~\ref{ex:prodFOR} (here), $R=\prod_nk[x]/(x^n)$\\
Noetherian $R$ with $F_*R$ Ohm--Rush $\Rightarrow$ $R\cong{}$regular ring $\times$ finitely many Artinian local rings & True & Proposition~\ref{prop:noethFOR} (here), with \cite[Thm.~1]{nme-regbracket}\\
Frobenius $F_*R$: pseudo-content $\Rightarrow$ flat & False & $R=k[x]/(x^2)$, after Proposition~\ref{prop:frob}; \cite[Ex.~7]{nme-regbracket}\\
content $\Rightarrow$ McCoy & True & \cite[(6.1)]{OhmRu-content}\\
McCoy $\Rightarrow$ weak content & False & $k[x]\to k[x,y]/(y^2-x^3)$ \cite[Example~1]{nme-McCoy}\\
content is local: content $\Leftrightarrow$ content at every maximal ideal $\Leftrightarrow$ $S_W$ content over $R_W$ for all $W$ & True & Proposition~\ref{prop:lg} (here); answers the question after \cite[Prop.~3.3]{nmeSh-OR2}\\
faithfully flat $S$, content at every maximal ideal, every map $R^n\to S$ with open pure locus $\Rightarrow$ content; over a Pr\"ufer domain, $n=1$ suffices & True & Corollary~\ref{cor:openpure}(a) (here), via \cite[Thm.~3.7.1, Prop.~3.7.2]{DET-MLiflat}\\
Noetherian $S$: locally Ohm--Rush $\Rightarrow$ Ohm--Rush & False & Example~\ref{ex:twist} (here); true over Dedekind $R$ \cite[Thm.~3.4]{nmeSh-OR3}\\
content is transitive & True & Corollary~\ref{cor:trans} (here); answers \cite[Question~5.2]{nmeSh-OR}\\
weak content $\Rightarrow$ primary ideals extend to primary ideals & True & Corollary~\ref{cor:primary} (here), from \cite[Prop.~2.5]{nmeSh-OR2}\\
pseudo-content (primary ideals extend to primary ideals) $\Rightarrow$ weak content & False & $k\to k[\varepsilon]/(\varepsilon^2)$, Proposition~\ref{prop:wcpseudo}; Frobenius, Proposition~\ref{prop:frob}\\
\hline
\end{longtable}

\begin{longtable}{L{7.4cm}L{2.9cm}L{4.6cm}}
\multicolumn{3}{l}{\normalsize\textbf{Table 2. Base change and polynomial extensions of $A\to B$.}}\\[2pt]
\hline
Statement & Status & Reference\\
\hline
\endfirsthead
\hline
Statement & Status & Reference\\
\hline
\endhead
Stably content $\Leftrightarrow$ polynomially stably content $\Leftrightarrow$ algebraically stably content $\Leftrightarrow$ faithfully flat, Mittag-Leffler, geometrically integral fibers & True, any base & Corollary~\ref{cor:C} (here)\\
Algebraically projective (retract of a polynomial algebra) $\Rightarrow$ stably content & True & after Corollary~\ref{cor:C} (here); strengthens \cite[Prop.~2.5(2)]{Pic-aflat}\\
Algebraically flat (direct limit of polynomial algebras): content $\Leftrightarrow$ Ohm--Rush, and stably content $\Leftrightarrow$ Mittag-Leffler & True & after Corollary~\ref{cor:C} (here)\\
Flat $B$: Ohm--Rush after every base change $\Leftrightarrow$ Mittag-Leffler & True & \cite[Prop.~6]{Pic-contenu}; proof clarified in Proposition~\ref{prop:picavet} (here)\\
Locally Mittag-Leffler $\Rightarrow$ Mittag-Leffler, for excellent regular $A$, $B$ & False & Examples~\ref{ex:twist} ($A=\mathbb{Z}$) and~\ref{ex:twistp} ($A=k[s]$, characteristic $p$) (here)\\
Locally Mittag-Leffler $\Rightarrow$ Mittag-Leffler, for flat, finitely presented $A\to B$ & True & Remark~\ref{rem:fpML} (here), via \cite{GrRa-platitude}\\
Locally stably content: stably content $\Leftrightarrow$ every map $A^n\to B$ has open pure locus & True, any base & Corollary~\ref{cor:openpure}(b) (here), via \cite[Thm.~3.7.1]{DET-MLiflat}\\
Directed union of polynomial rings in one variable over $A$ $\Rightarrow$ Mittag-Leffler, for excellent regular $A$, $B$ & False & Examples~\ref{ex:twist} and~\ref{ex:twistp} (here)\\
Stably McCoy $\Leftrightarrow$ stably content, for faithfully flat $A\to B$ & True & Remark~\ref{rem:mccoy} (here)\\
Stably weak content $\Leftrightarrow$ stably content, for faithfully flat $A\to B$ & True & Proposition~\ref{prop:stable} (here)\\
Stably power-content $\Leftrightarrow$ Mittag-Leffler with geometrically reduced fibers, for flat $A\to B$ & True & Proposition~\ref{prop:stable} (here)\\
Flat Mittag-Leffler map of Noetherian $\mathbb{F}_p$-algebras: stably power-content $\Leftrightarrow$ relative Frobenius $F_{B/A}$ injective after every base change & True & after Proposition~\ref{prop:stable} (here), via \cite[Thm.~3]{Dum-reduced}\\
Stably pseudo-content $\Leftrightarrow$ Mittag-Leffler, nonzero fibers geometrically irreducible with nilpotent zero-divisors, for flat $A\to B$ & True, any base & Proposition~\ref{prop:stablepseudo} (here)\\
Stably pseudo-content $\Rightarrow$ stably content, for faithfully flat $A\to B$ & False & $k\to k[\varepsilon]/(\varepsilon^2)$; $k\to k(s^{1/p})$, which is content; see after Proposition~\ref{prop:stablepseudo}\\
Stably power-content $\Rightarrow$ stably content, for faithfully flat $A\to B$ & False & $\mathbb{R}\to\mathbb{C}$; see after Proposition~\ref{prop:stablepseudo}\\
Pseudo-content in $n$ variables, for one $n\geq2$ $\Leftrightarrow$ stably pseudo-content, for flat $A\to B$ & True, any base & Corollary~\ref{cor:pseudotwo} (here)\\
For a field extension $L/K$ and $1\leq m\leq n$: $K[x_1,\dots,x_m]\to L[x_1,\dots,x_n]$ is pseudo-content $\Leftrightarrow$ $L/K$ is primary & True & Corollary~\ref{cor:pseudotwo} (here)\\
Flat $A\to B$ with geometrically integral fibers $\Rightarrow$ $R\to R\otimes_AB$ is content whenever it is Ohm--Rush & True, no Mittag-Leffler needed & Theorem~\ref{thm:gi} (here); $A\to B$ is then faithfully flat, since its fibers are nonzero\\
For a field extension $L/K$ and $2\leq m\leq n$: $K[x_1,\dots,x_m]\to L[x_1,\dots,x_n]$ is content $\Leftrightarrow$ $L/K$ is regular & True & Theorems~\ref{thm:main} and~\ref{thm:twovar} (here); settles the questions in \cite[\S4]{nmeSh-OR2}\\
Content in $n$ variables, for one $n\geq2$ $\Leftrightarrow$ stably content & True, any base & Theorem~\ref{thm:twovar} (here)\\
Gaussian in two variables $\Leftrightarrow$ stably Gaussian $\Leftrightarrow$ $A\to B$ is an isomorphism & True, any base & Proposition~\ref{prop:gausstwo} (here)\\
Flat $M$: Ohm--Rush over $A[x,y]$ $\Leftrightarrow$ Mittag-Leffler $\Leftrightarrow$ Ohm--Rush after every base change & True, any base & Proposition~\ref{prop:ORtwo} (here)\\
Flat $M$: Ohm--Rush over $A$ $\Rightarrow$ Ohm--Rush over $A[y]$ & False & \cite[Ex.~4.3.11]{DET-MLiflat}, $k[x]_{(x)}\to k[[x]]$\\
Flat $M$: Ohm--Rush over $A[x]$ $\Rightarrow$ Mittag-Leffler & False & Example~\ref{ex:onevar} (here), over $\mathbb{Z}_{(p)}$\\
Perfect residue fields, $B$ Mittag-Leffler: content in one variable $\Rightarrow$ stably content & True & Remark~\ref{rem:onevar} (here)\\
Perfect residue fields: content in one variable $\Rightarrow$ $B$ Mittag-Leffler & False & Example~\ref{ex:onevar} (here), over $\mathbb{Z}_{(p)}$, with $B$ an excellent regular Noetherian UFD\\
Content in one variable $\Rightarrow$ stably content, in general & False & \cite[Ex.~4.10]{nmeSh-OR2}; Example~\ref{ex:onevar} (Mittag-Leffler fails, over $\mathbb{Z}_{(p)}$)\\
Weak content in $n$ variables $\Rightarrow$ content in $n$ variables, in general & False & $L_n$, Example~\ref{ex:Ln}\\
\hline
\end{longtable}

\providecommand{\bysame}{\leavevmode\hbox to3em{\hrulefill}\thinspace}
\providecommand{\MR}{\relax\ifhmode\unskip\space\fi MR }
\providecommand{\MRhref}[2]{%
  \href{http://www.ams.org/mathscinet-getitem?mr=#1}{#2}
}
\providecommand{\href}[2]{#2}

\end{document}